\documentclass[a4paper, 12pt, reqno]{amsart}

\usepackage[protrusion=false,final]{microtype}
\usepackage[margin=1in]{geometry}
\usepackage{graphicx}
\usepackage{xcolor}
\usepackage{booktabs} 
\usepackage{amssymb}
\usepackage{amsmath}
\usepackage{mathtools}
\usepackage{hyperref}
\usepackage{cleveref}
\usepackage{enumerate}
\usepackage{enumitem}
\usepackage{bbm}

\numberwithin{equation}{section}

\theoremstyle{plain}
\begingroup
\newtheorem{theorem}{Theorem}[section]

\newtheorem{proposition}[theorem]{Proposition}

\endgroup
\theoremstyle{definition}
\begingroup
\newtheorem{definition}[theorem]{Definition}

\endgroup
\theoremstyle{remark}
\begingroup
\newtheorem{remark}[theorem]{Remark}
\endgroup

\renewcommand{\o}{\Omega}

\newcommand\e{\varepsilon}
\newcommand{\R}{\mathbb{R}}
\newcommand{\N}{\mathbb{N}}
\newcommand{\Z}{\mathbb{Z}}
\newcommand{\Q}{\mathbb{Q}}
\renewcommand{\S}{\mathbb{S}}
\newcommand{\p}{\mathrm{Per}}

\newcommand{\dhno}{\,\mathrm{d}{\mathcal H}^{N-1}}
\newcommand{\hno}{{\mathcal H}^{N-1}}

\newcommand{\wkstr}{\xrightharpoonup{*}}

\newcommand{\liminfn}{\underset{n \to \infty}{\liminf}\;}

\newcommand{\limn}{\underset{n \to \infty}{\lim}\;}

\newcommand{\restr}{%
	\,\raisebox{-.127ex}{\reflectbox{\rotatebox[origin=br]{-90}{$\lnot$}}}\,%
}

\DeclarePairedDelimiter\ceil{\lceil}{\rceil}

\newcommand{\dd}{\mathrm{d}}
\def\ca{\mathbbmss{1}}

\newcommand{\leb}[1]{\mathcal{L}^{N}\left(#1\right)}

\title[Homogenization and phase separation]{Homogenization and phase separation with fixed wells -- The subcritical case}
\author[R. Cristoferi] {Riccardo Cristoferi} 
\author[I. Fonseca] {Irene Fonseca} 
\author[L. Ganedi] {Likhit Ganedi} 

\begin{document}
	\begin{abstract}
		We study phase separation in periodic heterogeneous media in the regime in which the transition-layer scale $\varepsilon$ is much smaller than the periodicity scale $\delta$. We prove that the simultaneous $\Gamma$-limit as $\varepsilon,\delta\to0$ with $\varepsilon/\delta\to0$ coincides with the iterated limit obtained by first sending $\varepsilon\to0$ and then sending $\delta\to0$. The main difficulty is to justify rigorously the passage from a diffuse bulk energy to a homogenized surface energy. Our argument uses a scalar coarea-based strategy and a comparison with plane-like minimizers for the induced interfacial metric. For technical reasons, we restrict ourselves to scalar-valued phase fields and to a special class of multiplicative potentials.
	\end{abstract}
	\maketitle

	%%%%%%%%%%%%%%%%%%%%%%%%%%%%%%%%%%%%%%%%%%%%%%%%%
	%%%%%%%%%%%%%%%%%%%%%%%%%%%%%%%%%%%%%%%%%%%%%%%%%
	%%%%%%%%%%%%%%%%%%%%%%%%%%%%%%%%%%%%%%%%%%%%%%%%%
	%%%%%%%%%%%%%%%%%%%%%%%%%%%%%%%%%%%%%%%%%%%%%%%%%

	\tableofcontents
	
	\section{Introduction}
	This paper is part of a program initiated in \cite{CriFonHagPop} (see also \cite{CriFonHagPop_Err}), \cite{CFG_moving_sub}, and \cite{CFG_fixed_sup} devoted to the asymptotic analysis, as $\varepsilon,\delta\to0$, of the functionals
	\[
	\mathcal{E}_{\varepsilon,\delta}(u)\coloneqq
	\int_\o \left[\, \frac{1}{\e} W\left( \frac{x}{\delta}, u(x) \right) 
	\,+ \e|\nabla u(x)|^2 \,\right] \dd x.
	\]
	Here, $N\geq 2$, $\Omega\subset\R^N$ is a bounded, connected open set with Lipschitz boundary, and $W:\R^N\times\R\to[0,\infty)$ is periodic in its first variable and has two fixed wells $a,b\in\R$ (see Section \ref{sec:assumptions} for the precise assumptions).
	In \cite{CriFonHagPop} and \cite{CFG_fixed_sup}, we treated, respectively, the cases where $\varepsilon=\delta$ and $\delta\ll\varepsilon$, for vector-valued phase fields $u\in W^{1,2}(\Omega;\R^M)$ with $M\geq 1$. In this paper, we study the remaining regime where $\varepsilon\ll\delta$ for scalar-valued phase fields when $M=1$.
	
	Our goal is to identify a functional $\mathcal{E}_\infty: L^1(\o)\to[0,+\infty]$ that describes the variational asymptotics of the functional $\mathcal{E}_{\e,\delta}$ when $\e,\delta\ll1$.
	In particular, for a prescribed phase volume $m\in(0,|\Omega|)$, we consider the constrained problem
	\begin{equation}\label{eq:pb_F_n}
		\min \left\{ \mathcal{E}_{\e,\delta}(u) : \int_\Omega u(x)\,\dd x = m  a + (|\Omega|-m)b\right\}.
	\end{equation}
	For an extensive overview of fluid-fluid phase separation, we refer the reader to the introduction of \cite{CriGra}.
	We focus here on the features specific to the present scale regime.
	
	The two main outcomes of \cite{CriFonHagPop} (see also \cite{CriFonHagPop_Err}), \cite{CFG_moving_sub}, and \cite{CFG_fixed_sup} can be summarized as follows: 
    In each of the three regimes
		\begin{equation}\label{eq:regimes}
		\delta\ll\e,\quad\quad\quad \delta\sim\e,\quad\quad\quad \e\ll\delta
		\end{equation}
	\begin{itemize}
		\item [(i)] the limiting functional $\mathcal{E}_\infty$ is an interfacial energy of the form
		\[
		\mathcal{E}_\infty(u)\coloneqq \int_{\partial^* E\cap\Omega} \sigma(\nu_E(x))\dhno(x),
		\]
		where $u=a\ca_{E} + b\ca_{\Omega\setminus E}$ for a set $E\subset\Omega$ of finite perimeter in $\Omega$, and $\mathcal{E}_\infty(u)=+\infty$ otherwise.
		Here, $\nu_E(x)$ denotes the measure-theoretic normal to the set $E$ at the point $x$, and the definition of the limiting surface energy density $\sigma$ depends on the scale regime.
		\item [(ii)] In the regime $\delta\ll\e$ studied in \cite{CFG_fixed_sup}, and in the regime $\e\ll\delta$ treated here, the simultaneous limit functional $\mathcal{E}_\infty$ agrees with the appropriate iterated limit obtained by first sending the smaller parameter to zero while keeping the other fixed, and then by sending the remaining parameter to zero.
		This is what is commonly referred to as \emph{separation of scales}.
	\end{itemize}
	Note that in \cite{CriFonHagPop} and in \cite{CFG_fixed_sup} we were able to treat vector-valued phase fields, namely $u\in W^{1,2}(\Omega; \R^M)$ with $M\geq1$.
	In the present regime, our proof is restricted to the scalar case and, for the liminf inequality, to a multiplicative class of potentials described in Section \ref{sec:assumptions}.
    The construction of the recovery sequence performed in Theorem \ref{thm:limsup} holds for a more general class of potentials and does not use the multiplicative structure of the potential.
	In the vector-valued case, we still expect a surface energy limit, but its energy density should have a more involved geodesic 
    (see \cite{CriDel}).
	
	The fact that the limiting description is independent of the particular infinitesimal sequences $\{\e_n\}_n$ and $\{\delta_n\}_n$ provided their ratio lies in the prescribed regime is important for numerical simulations, since one only has to then care about the \emph{order} of the parameters $\delta$ and $\e$.
	As it turns out, $\mathcal{E}_\infty$ is isotropic only in the first regime in \eqref{eq:regimes}, while in the other two it is anisotropic.
	In Section \ref{sec:example}, we give an explicit example in which the surface tension obtained for $\varepsilon\ll\delta$ is genuinely anisotropic.
	
	The importance of (ii) is that it rigorously justifies the heuristics to identify the limiting functional $\mathcal{E}_\infty$ in the first and the last regime in \eqref{eq:regimes} by sending one parameter to zero at a time.
	We next describe the iterated-limit heuristic for the regime $\e\ll\delta$.
	Fix $\delta>0$, and define
	\begin{equation}\label{eq:F_0_delta}
		F^\delta_\e (u) \coloneqq \int_\o \left[\, \frac{1}{\e} W\left(\frac{x}{\delta}, u(x) \right) \,+ \e|\nabla u(x)|^2 \,\right] \dd x.
	\end{equation}
	The results of \cite{CriGra} and \cite{Ishige} identify the $\Gamma$-limit of the family $\{F^\delta_\e\}_{\e}$, as $\e\to0$:
	\begin{equation}\label{eq:F_tilde_0_delta}
		F^\delta_0(u) \coloneqq \int_{\partial^* E\cap\Omega} \dd_W\left(\frac{x}{\delta} \right)\dhno(x),
	\end{equation}
	if $u=a\ca_{E} + b\ca_{\Omega\setminus E}$ for some set $E\subset\Omega$ of finite perimeter in $\Omega$.
    Here, $\dd_W(x)$ is the geodesic distance between the two wells in the degenerate metric with line element $2\sqrt{W(x,\cdot)}$; namely
	 \[
	 \dd_W(x)\coloneqq \inf_\gamma \int_{-1}^1 2\sqrt{W(x,\gamma(t))}|\gamma'(t)| \dd t,
	 \]
	 where the infimum is taken over all curves $\gamma\in W^{1,1}([-1,1])$ connecting $a$ and $b$ that are Lipschitz away from points $\{a,b\}$.
	The second step is to homogenize the surface energy $F^\delta_0$ as $\delta\to0$.
	The theory of plane-like minimizers introduced by Caffarelli and De La Llave in \cite{CaffaDeLa} (see also \cite{ChaThou}\cite{CaffarelliCordoba1995}) yields, for each $\nu\in\S^{N-1}$, a set $E_\nu\subset\R^N$ of locally finite perimeter (see Proposition \ref{prop:pl}), such that
	\[
	\sigma(\nu) \coloneqq \lim_{T\to\infty} \frac{1}{T^{N-1}}
	\int_{\partial^* E_\nu \cap TQ_\nu} \dd_W(x)\,\dhno(x),
	\]
	where $Q_\nu\subset\R^N$ is a unit cube with two faces orthogonal to $\nu$. The $\Gamma$-limit of $\{F^\delta_0\}_\delta$ as $\delta\to0$ with respect to the strong $L^1(\Omega)$ convergence is
	\[
	F^0_0(u)\coloneqq \int_{\partial^* E \cap \Omega} \sigma(\nu_E(x))\dhno(x),
	\]
	if $u=a\ca_{E} + b\ca_{\Omega\setminus E}$ for some set $E\subset\Omega$ of finite perimeter in $\Omega$.\\
	
	The main novelty of this paper, as well as the principal source of technical challenges, is to rigorously justify the passage from the functional $F^\delta_\e$ defined in \eqref{eq:F_0_delta} to the functional $F^\delta_0$ defined in \eqref{eq:F_tilde_0_delta}. Indeed, notice that we need to compare a \emph{bulk} energy with a \emph{surface} energy.
	This differs substantially from the regime $\delta\ll\e$, where the same heuristics require justifying the limit of the \emph{bulk} energy
	\[
	F_\delta^\e (u) \coloneqq \int_\o \left[\, \frac{1}{\e} W\left(\frac{x}{\delta}, u(x) \right) \,+ \e|\nabla u(x)|^2 \,\right] \dd x
	\]
	to the \emph{bulk} energy
	\[
	F_0^\e (u) \coloneqq \int_\o \left[\, \frac{1}{\e} W_{\mathrm{hom}}\left(u(x) \right) \,+ \e|\nabla u(x)|^2 \,\right] \dd x,
	\]
	where
	\[
	W_{\mathrm{hom}}(p)\coloneqq \frac{1}{|Q|}\int_Q W(y,p) \dd y,
	\]
	for $p\in\R$, where $Q\subset\R^N$ is the periodicity cell of the map $x\mapsto W(x,p)$.
	In this case, we only need to \emph{`substitute'} the term
	\[
	W\left(\frac{x}{\delta}, u(x) \right)
	\]
	with the term
	\[
	W_{\mathrm{hom}}\left(u(x) \right).
	\]
	This was done in \cite{CFG_fixed_sup} by using the unfolding operator (see also \cite{CriPig} for a simpler argument).
	On the other hand, in the regime $\e\ll\delta$ treated in this paper, we have to rigorously justify `substituting' the \emph{bulk measure}
	\[
	\mu_\delta\coloneqq \left[\, \frac{1}{\e} W\left(\frac{x}{\delta}, u(x) \right) \,+ \e|\nabla u(x)|^2 \,\right]\,\dd\mathcal{L}^N
	\]
	with the \emph{surface measure}
	\[
	\lambda_\delta\coloneqq  \dd_W\left( \frac{x}{\delta} \right)\;\hno\restr\partial^*E.
	\]
	The strategy is described in Section \ref{sec:Strategy}.

	%%%%%%%%%%%%%%%%%%%%%%%%%%%%%%%%%%%%%%%%%%%%%%%%%
	%%%%%%%%%%%%%%%%%%%%%%%%%%%%%%%%%%%%%%%%%%%%%%%%%
	%%%%%%%%%%%%%%%%%%%%%%%%%%%%%%%%%%%%%%%%%%%%%%%%%
	%%%%%%%%%%%%%%%%%%%%%%%%%%%%%%%%%%%%%%%%%%%%%%%%%

	\subsection{Assumptions and main results}\label{sec:assumptions}
	
	Let $\o\subset\R^N$ be a bounded domain with Lipschitz boundary, and let $Q\coloneqq (-1/2,1/2)^N$ be the unit cube in $\R^N$ centered at the origin.
	For $\mathcal{L}^N$-a.e. $x\in\o$, write
	\begin{equation}\label{eq:xy}
		x=\lfloor x \rfloor +y,
	\end{equation}
	where $y\in Q$ and $\lfloor x \rfloor\in \Z^N$ is the integer part of $x\in\R^N$.
	Let $W:\R^N\times\R\to[0,+\infty)$ be a Carath\'{e}odory function satisfying the following hypotheses:
	\begin{enumerate}[label=(W\arabic*), ref=(W\arabic*)]
		\item \label{W1} The map $x\mapsto W(x,p)$ is $Q$-periodic for all $p \in \R$; 
		\item \label{W2} There exist $a,b\in\R$, $a\neq b$, such that 
		\[
		W(x,p)=0 \iff p \in \{a,b\},
		\]
		for all $x\in\Omega$;
		\item \label{W3} There exists $R>0$ such that, for $\mathcal{L}^N$-a.e. $x\in Q$,
		\[
		W(x,p)\geq \frac{1}{R}|p|
		\]
		whenever $|p|\geq R$;
		\item \label{W4} There is a partition $G_1,\dots,G_k\subset Q$ of $Q$, such that each $G_i$ is open, and $\partial G_i\cap Q$ is piecewise affine. Moreover, for each $i\in\{1,\dots,k\}$, there is a locally Lipschitz continuous function $W_i:\overline{G_i}\times\R\to[0,\infty)$ such that, for every $y\in Q$, and for all $p\in\R$,
		\[
		W(y,p) = 
		\left\{
		\begin{array}{ll}
			W_i(y,p) & \text{ if } y\in G_i,\\
			& \\
			\min\{ W_j(y,p) : j\in\{1,\dots, k\}, y\in \partial G_j \} & \text{ if } y\in Q\setminus\bigcup_{i=1}^k G_i.
		\end{array}
		\right.
		\]
		\item \label{W5} There exist a locally Lipschitz continuous function $\widetilde{W}:\R\to[0,+\infty)$, and, for $i=1\dots,k$, a locally Lipschitz continuous function $f_i:\overline{G_i}\to(0,\infty)$ such that
		\[
		W_i(y,p) = f_i(y) \widetilde{W}(p),
		\]
		for all $y\in Q$, $p\in\R$, and $i=1\dots,k$. Moreover, we assume that there exists $C>0$ such that
        \[
        |f_i(x) - f_j(x)| \geq C,
        \]
        for all $i, j\in \{1,\dots, k\}$ with $i\neq j$, and all $x\in\partial G_i\cap \partial G_j$.
	\end{enumerate}
	
	\begin{remark}
		Note that all of our results also hold when the periodicity of $W$ in the first variable is with respect to any other basis of $\R^N$ (equivalently, with respect to any other periodicity cell).
	\end{remark}
	
	\begin{remark}
		Assumption \ref{W4} accommodates material inclusions, across whose interfaces the material properties might have jump discontinuities.
		Note that, by its definition, the function $x\mapsto W(x,p)$ is lower semicontinuous for all $p\in\R$.
		We are currently considering the extension of the class of admissible material inclusions.
	\end{remark}
	
	\begin{remark}
		We expect Assumption \ref{W5} to be purely technical.
        The multiplicative nature of the potential is used in the liminf inequality (see Theorem \ref{thm:liminf}), while the uniform separateness between the functions $f_i$ is needed when we establish the existence of plane-like minimizers for our lower semicontinuous geodesic distance (see Theorem \ref{thm:Caffa_lsc}).
        In particular, the compactness and the limsup inequality hold without assuming \ref{W5}.
        We are currently investigating the corresponding liminf inequality in the absence of this assumption.       
	\end{remark}
	
	We now introduce the family of functionals studied in this paper.
	
	\begin{definition}\label{def:functional_En}
		Let $\{\e_n\}_{n}, \{\delta_n\}_{n}\subset(0,\infty)$.
		For each $n\in\N$, define $\mathcal{E}_n: L^1(\o)\to[0,+\infty]$ by
		\[
		\mathcal{E}_n (u) \coloneqq \begin{dcases} 
			\int_\o \left[\, \frac{1}{\e_n} W\left( \frac{x}{\delta_n}, u(x) \right)  \,+ \e_n|\nabla u(x)|^2 \,\right] dx & \textup{if } u\in W^{1,2}(\o),\\[5pt]
			+\infty & \textup{otherwise.}
		\end{dcases}
		\]
	\end{definition}
	
	\begin{definition}
		We write $u\in BV(\Omega;\{a,b\})$ if $u\in BV(\Omega)$ and $u(x)\in\{a,b\}$ for a.e. $x\in\Omega$.
	\end{definition}
	
	Our first main result is the following compactness theorem.
	
	\begin{theorem}\label{thm:main_compactness}
		Let $\{\e_n\}_{n}, \{\delta_n\}_{n}\subset(0,\infty)$ be infinitesimal sequences such that
		\[
		\lim_{n\to\infty}\frac{\e_n}{\delta_n}= 0.
		\]
		Assume that \ref{W1}-\ref{W3} hold and that
		\begin{equation}\label{eq:lower_bound_W}
			\inf_{y\in Q} W(y,p)>0
		\end{equation}
		for all $p\notin\{a,b\}$.
		Let $\{u_n\}_n\subset L^1(\o)$ satisfy
		\[
		\sup_{n\in\N} \mathcal{E}_n(u_n) < \infty.
		\]
		Then, there exist $u\in BV(\Omega;\{a,b\})$ and a subsequence $\{u_{n_k}\}_k$ such that $u_{n_k}\to u$ strongly in $L^1(\o)$.
	\end{theorem}
	
	\begin{remark}
		If \ref{W4} and \ref{W5} hold, then \eqref{eq:lower_bound_W} is automatically satisfied.
	\end{remark}
	
	We next introduce the limiting functional, beginning with its interfacial energy density. Because the potential $W$ might have jump discontinuities in its first variable, the definition must account for interfaces between the sets $G_i$.
	
	\begin{definition}\label{def:dw}
		Assume that the potential $W$ satisfies the structural assumptions \ref{W4} and \ref{W5}.
		Define $\dd_W:\R^N\to(0,\infty)$ by
		\[
		\dd_W(x)\coloneqq  \min\left\{\sqrt{f_i(x)} : i\in\{1,\dots,k\} \text{ such that } x\in \overline{G}_i \right\} \int_a^b 2\sqrt{\widetilde{W}(s)}\,\dd s,
		\]
		for $x\in Q$, and extended $Q$-periodically to $\R^N$.
	\end{definition}
	
	\begin{remark}\label{rem:writing_dW}
		Note that if there exists only one index $i\in\{1,\dots,k\}$ such that $x\in \overline{G_i}$, then
		\[
		\dd_W(x) = \sqrt{f_i(x)} \int_a^b 2\sqrt{\widetilde{W}(s)}\,\dd s.
		\]
		If there are two indexes $i\neq j\in\{1,\dots,k\}$ such that $x\in\partial G_i\cap \partial G_j$, then the definition of $\dd_W(x)$ is conform to the requirement in \ref{W4}.
	\end{remark}
	
	To state our $\Gamma$-convergence result, we need to introduce a special set that will allow us to define the limiting energy density.
	This is what was called a \emph{plane-like minimizer} in the seminal paper \cite{CaffaDeLa} by Caffarelli and De La Llave for the case of continuous energy densities. In Section \ref{sec:tech_plane}, we extend their result to lower semicontinuous integrands (see Theorem \ref{thm:Caffa_lsc}).
	
	\begin{proposition}\label{prop:pl}
    Assume \ref{W1}, \ref{W2}, and \ref{W4}.
		For each $\nu\in\S^{N-1}$, let $Q_\nu\subset\R^N$ be a unit cube with two faces orthogonal to $\nu$.
		There exists a set $E_\nu\subset\R^N$ of locally finite perimeter such that the following properties hold:
		\begin{itemize}
			\item[(i)] For all open cubes $D\subset\R^N$,
			\[
			\int_{\partial^* E_\nu \cap D} \dd_W(x)\,\dhno(x) \leq 
			\int_{\partial^* F \cap D} \dd_W(x)\,\dhno(x),
			\]
			for all $F\subset\R^N$ with $F\triangle E_\nu\subset\subset D$;
			\item[(ii)] There exists $M>0$, independent of $\nu$, such that
			\[
				\partial E_\nu \subset \{ x\in\R^N \,:\, |x\cdot \nu|\leq M \},
            \]
            \[
				\R^N\setminus E_\nu \subset \{ x\in\R^N \,:\, x\cdot \nu \geq M \},\quad\quad
				E_\nu \supset \{ x\in\R^N \,:\, x\cdot \nu \leq -M  \};
			\]
			\item[(iii)] The limit
			\[
			\sigma_{\dd_W}(\nu)\coloneqq \lim_{T\to\infty} \frac{1}{T^{N-1}}
			\int_{\partial^* E_\nu \cap TQ_\nu} \dd_W(x)\,\dhno(x)
			\]
			exists and is finite.
		\end{itemize}
		Here, $\partial^*  E_\nu$ denotes the reduced boundary of the set $E_\nu$, and where $\nu_{E_\nu}(x)\in\S^{N-1}$ is the measure theoretic exterior normal to it at the point $x\in \partial^*  E_\nu$.
		We use analogous notation for the set $F$.
	\end{proposition}
	
	\begin{remark}
		Proposition \ref{prop:prop_wide_sigma} shows that $\sigma_{\dd_W}(\nu)$ is independent of the choice of the cube $Q_\nu$ and that the positively one-homogeneous extension of $\sigma_{\dd_W}$ is convex, Lipschitz continuous, and even.
	\end{remark}
	
	\begin{remark}
		Proposition \ref{prop:cell_plane-like} yields the equivalent formula
		\[
		\sigma_{\dd_W}(\nu) = \lim_{T\to\infty} \frac{1}{T^{N-1}}
		\inf\left\{ \int_{\partial^* F \cap TQ_\nu} \dd_W(x)\,\dhno(x) 
		\,:\,  F\triangle \nu^\perp_- \subset\subset TQ_\nu  \right\},
		\]
        where $\nu^\perp_-\coloneqq\{x\in\R^N : x\cdot\nu\leq 0\}$.
		This expression is reminiscent of a cell formula obtained by a blow-up technique. Indeed, this is precisely the strategy used to establish the lower bound in Theorem \ref{thm:liminf}. The minimized energy is the one formally obtained from $\mathcal{E}_n$ by sending $\varepsilon_n\to0$.
	\end{remark}
	
	We now define the limiting energy.
	
	\begin{definition}\label{def:limiting_energy}
		Define $\mathcal{E}_\infty:L^1(\Omega)\to[0,+\infty]$ is given by
		\[
		\mathcal{E}_\infty(u)\coloneqq\left\{
		\begin{array}{ll}
			\displaystyle \int_{\partial^*\{u=a\}\cap\Omega} \sigma_{\dd_W}(\nu_{\partial^*\{u=a\}}(x))\,\dhno(x), & \text{ if } u\in BV(\Omega;\{a,b\}),\\
			& \\
			+\infty & \text{ else},
		\end{array}
		\right.
		\]
		where, for each $\nu\in\S^{N-1}$, the quantity $\sigma_{\dd_W}(\nu)$ is introduced in Proposition \ref{prop:pl} (iii).
	\end{definition}
	
	\begin{remark}
		In general, the energy $\mathcal{E}_\infty$ is anisotropic in the interfacial normal $\nu$, but homogeneous in the space variable $x$.
		The anisotropic character of the energy comes from the fact that hypersurfaces with a different orientation might be approximated differently at the level of the energy $\mathcal{E}_n$. In Section \ref{sec:example}, we provide an explicit example where the limiting energy is genuinely anisotropic.
	\end{remark}
	
	Our second main result is the following $\Gamma$-convergence theorem.
	
	\begin{theorem}\label{thm:main_gamma_limit}
		Let $\{\e_n\}_{n}, \{\delta_n\}_{n}\subset(0,\infty)$ be infinitesimal sequences satisfying
		\begin{equation}\label{eq:ratio}
		\lim_{n\to\infty}\frac{\e_n}{\delta_n}= 0.
		\end{equation}
		Assume that \ref{W1}-\ref{W5} hold.
		Then, $\{\mathcal{E}_n\}_n$ $\Gamma$-converges $\mathcal{E}_\infty$ with respect to the strong $L^1(\Omega)$ topology.
	\end{theorem}

	\begin{remark}
		We note that both of the above results are independent of the sequences $\{\e_n\}_{n}, \{\delta_n\}_{n}$, as long as they satisfy the asymptotic ratio \eqref{eq:ratio}.
	\end{remark}
	
	\begin{remark}
		We observe that the compactness result Theorem \ref{thm:main_compactness} also holds for vector-valued $u\in W^{1,2}(\Omega;\R^M)$, for $M\geq 1$.
	\end{remark}
	
	Finally, we consider the mass-constrained functional. The arguments of the proofs we used for the unconstrained functional are stable enough to be carried over to this case as well.
	
	\begin{definition}\label{def:mass_constrain_functional}
		Let $m\in(0,|\Omega|)$. We define the mass constrained functional $\widetilde{\mathcal{E}}_n:L^1(\Omega)\to[0,+\infty]$  as
		\[
		\widetilde{\mathcal{E}}_n (u;m) \coloneqq \begin{dcases} 
			\mathcal{E}_n(u) & \textup{if } u\in W^{1,2}(\o),\, \int_\Omega u\, dx = ma+(|\o|-m)b,\\[5pt]
			+\infty & \textup{else.}
		\end{dcases}
		\]
	\end{definition}
	
	We also define the candidate limiting functional. As usual, we expect the mass constraint to \emph{pass to the limit}.
	
	\begin{definition}
		Let $m\in(0,|\Omega|)$. We define the functional  $\widetilde{\mathcal{E}}_\infty:L^1(\Omega)\to[0,+\infty]$  as
		\[
		\widetilde{\mathcal{E}}_\infty (u;m) \coloneqq \begin{dcases} 
			\mathcal{E}_\infty(u)  & \textup{if } u\in BV(\o;\{a,b\}),\, \int_\Omega u\, dx = ma+(|\o|-m)b,\\[5pt]
			+\infty & \textup{else.}
		\end{dcases}
		\]   
	\end{definition}

	\begin{theorem}\label{thm:main_mass_constrain}
		Let $m\in(0,|\Omega|)$ and $\{\e_n\}_{n}, \{\delta_n\}_{n}$ be infinitesimal sequences such that
		\[
		\lim_{n\to\infty}\frac{\e_n}{\delta_n}= 0.
		\]
		Then, the following hold:
		\begin{itemize}
			\item[(i)] Assume that \ref{W1}, \ref{W2}, and \ref{W3} hold, and that
			\begin{equation}\label{eq:lower_bound_W_mass}
				\inf_{y\in Q} W(y,p)>0
			\end{equation}
			for all $p\notin\{a,b\}$.
			Let $\{u_n\}_n\subset L^1(\o)$ be such that
			\[
			\sup_{n\in\N} \widetilde{\mathcal{E}}_n (u_n;m) < \infty.
			\]
			Then, there exist $u\in BV(\Omega;\{a,b\})$ and a subsequence $\{u_{n_k}\}_k$ such that $u_{n_k}\to u$ strongly in $L^1(\o)$.
			\item[(ii)] Assume \ref{W1}-\ref{W5} to hold.
			Then, the sequence of functionals $\{\widetilde{\mathcal{E}}(\cdot;m)_{\varepsilon_n,\delta_n}\}_n$ $\Gamma$-converges to the functional $\widetilde{\mathcal{E}}(\cdot;m)_\infty$ with respect to the strong $L^1(\Omega)$ topology.
		\end{itemize}
	\end{theorem}

	%%%%%%%%%%%%%%%%%%%%%%%%%%%%%%%%%%%%%%%%%%%%
	%%%%%%%%%%%%%%%%%%%%%%%%%%%%%%%%%%%%%%%%%%%%
	%%%%%%%%%%%%%%%%%%%%%%%%%%%%%%%%%%%%%%%%%%%%
	%%%%%%%%%%%%%%%%%%%%%%%%%%%%%%%%%%%%%%%%%%%%

	\subsection{Overview of the paper and main ideas}\label{sec:Strategy}
 
We begin in Section \ref{sec:preliminaries} by recalling the principal facts concerning plane-like
minimizers and sets of finite perimeter. Because the theory of plane-like
minimizers was developed for continuous integrands, in Section \ref{sec:tech_plane} we extend it
to lower-semicontinuous integrands, thereby allowing for material inclusions.
The main idea is to approximate the lower-semicontinuous potential by
continuous potentials and obtain a set minimizer for the original
potential as a limit of plane-like minimizers for the approximating potentials.
Although this limit need not be unique, the structure of the discontinuities of
the potential provides precise control over the behavior of the approximating
minimizers. In particular, we derive uniform perimeter estimates that allow us
to pass to the limit and recover the local minimality of the limiting set.
 
Under our assumptions, the compactness of sequences with uniformly bounded
energy follows from standard arguments; see Section \ref{sec: compactness}.
 
Section \ref{sec:liminf} is devoted to the proof of the liminf inequality; see Theorem \ref{thm:liminf}. We now describe the main new ideas needed to compare the bulk
energy
\[
\int_\Omega \left( \frac{1}{\varepsilon}\,
W\!\left(\frac{x}{\delta}, u(x)\right)
+ \varepsilon\,|\nabla u(x)|^2 \right) dx
\]
with the surface energy
\[
\int_{\partial^* E} \dd_W\!\left(\frac{x}{\delta}\right) \dhno(x).
\]
 
Consider a sequence $\{u_n\}_n$ converging in $L^1(\Omega)$ to some
$u \in BV(\Omega;\{a,b\})$. We use a blow-up argument to analyze the energy
pointwise at a jump point $x_0 \in J_u$, introducing an infinitesimal mesoscale $r_m$, with $r_m\to0$ as $m\to\infty$. More precisely, we must prove that
\[
\lim_{m\to\infty} \lim_{n\to\infty}
\frac{1}{r_m^{N-1}}
\int_{Q_\nu(x_0,r_m)}
\left( \frac{1}{\varepsilon_n}\,
W\!\left(\frac{x}{\delta_n}, u_n\right)
+ \varepsilon_n |\nabla u_n|^2 \right) dx
\;\geq\; \sigma_{d_W}\big(\nu_u(x_0)\big),
\]
where $Q_\nu(x_0,r_m)$ is a cube of side length $r_m$, centered at $x_0$, with
two faces orthogonal to $\nu_u(x_0)$, the measure-theoretic exterior unit
normal to $\{u=a\}$.
 
The argument has two main ingredients. The first is a De Giorgi--type slicing
lemma; see Proposition~3.6. It allows us to modify $\{u_n\}_n$ near the
boundary of $Q_\nu(x_0,r_m)$ so that the modified sequence agrees there with a
mollification of $u$. Consequently, on the boundary of the rescaled cube, the
transition is confined to a layer whose width is of order $\varepsilon_n$.
Constructing this modification requires a careful optimization of all the
parameters involved.
 
The second ingredient is the coarea formula, which converts the bulk integral
into integrals over level sets. This is the step at which the scalar-valued
nature of the phase field is essential. We then compare the energy of each
level set with that of a plane-like minimizer for $\dd_W$. To illustrate the
argument, suppose that $k=1$ and $x \in G_1$. By the multiplicative structure
in assumption (W5), Definition~1.8 gives
\[
d_W(x) = \sqrt{f_1(x)}\; \dd_{\widetilde{W}},
\qquad
\dd_{\widetilde{W}} := \int_a^b 2\sqrt{\widetilde{W}(s)}\, ds.
\]
Thus, up to the multiplicative constant $\dd_{\widetilde{W}}$, the weight $\dd_W(x)$ equals
$\sqrt{f_1(x)}$. It follows that the plane-like minimizers associated with
$\dd_W$ coincide with those associated with $\sqrt{f_1}$. Delicate estimates on
the modified sequence near the boundary of the mesoscale cube then allow us to
compare the energy of a level set with the energy of the corresponding
plane-like minimizer.
 
In Section \ref{sec:limsup}, we construct a recovery sequence for the mass-constrained problem; see Theorem \ref{thm:main_mass_constrain}. The recovery-sequence construction itself does not
require assumption \ref{W5}. Standard arguments reduce the problem to constructing
a recovery sequence for a flat interface, that is, for a set of the form
\[
F := \{x\cdot\nu \leq c\} \cap \Omega,
\]
where $\nu \in \mathbb{S}^{N-1}$ and $c \in \R$. We consider a plane-like
minimizer $E_\nu \subset \R^N$ associated with the direction $\nu$. To estimate
its energy, we first assume that $\nu$ is a rational direction, meaning that
$\lambda\nu \in \Z^N$ for some $\lambda > 0$. By periodicity, and up to a
controlled error, the limiting energy density $\sigma_{\dd_W}(\nu)$ can be
approximated by
\[
\frac{1}{T^{N-1}} \int_{TQ_\nu \cap \partial^* E_\nu} \dd_W(y)\, \dhno(y)
\]
for a suitable $T > 0$. We may choose $T$ so that both the potential and the
plane-like minimizer $E_\nu$ are $TQ_\nu$-periodic.
 
We next rescale $TQ_\nu \cap \partial^* E_\nu$ by $\delta$ and use translated
copies of the resulting set to cover $\partial F$. Results of the first author
with Gravina \cite{CriGra}, together with more recent work with Deutsch and
Pignatelli \cite{CriDeuPig}, provide a recovery sequence for the energy
\[
\int_{TQ_\nu \cap \partial^* E_\nu} \dd_W(y)\, \dhno(y).
\]
The $TQ_\nu$-periodicity of $E_\nu$ implies that this recovery sequence is
periodic up to a small boundary error. We can therefore use $\delta$-rescaled
copies of it to obtain the desired global recovery sequence. A careful
accounting of the controlled errors yields convergence of the energies.
 
It remains to enforce the mass constraint, and this requires a genuinely new
argument. In the standard setting (see, for example, \cite{baldo} or the
detailed modern treatment in \cite{CriPig}), the difference between the masses
of $u_n$ and $u$ is of order $\varepsilon_n$, corresponding to the volume of
the region in which the optimal profile is used. Here, however, the optimal
profile is placed around the boundary of a plane-like minimizer, which is
known only to lie within a $\delta_n$-tubular neighborhood of the limiting
interface. The resulting mass discrepancy may therefore be of order
$\delta_n$, which is larger than $\varepsilon_n$ in the regime considered
here. Section~6 develops a localized mass-correction argument that removes
this discrepancy while preserving the asymptotic energy estimate.

	%%%%%%%%%%%%%%%%%%%%%%%%%%%%%%%%%%%%%%%%%%%%
	%%%%%%%%%%%%%%%%%%%%%%%%%%%%%%%%%%%%%%%%%%%%
	%%%%%%%%%%%%%%%%%%%%%%%%%%%%%%%%%%%%%%%%%%%%
	%%%%%%%%%%%%%%%%%%%%%%%%%%%%%%%%%%%%%%%%%%%%

\subsection{Literature review}

Oscillations in the potential have been studied in \cite{CriFonHagPop} (see also \cite{Hagerty}) and \cite{CFG_fixed_sup} for the case of fixed wells in the regime $\varepsilon\sim\delta$ (see also \cite{Mar} and \cite{Don}), and $\delta\ll\varepsilon$, respectively.
In \cite{CFG_moving_sub}, the authors of the
present paper considered the regime $\varepsilon \ll \delta$ for potentials
with spatially dependent wells. They identified an intermediate scale at which
the first-order $\Gamma$-limit gives rise to microscopic phase separation. The
results of the present paper will be instrumental in understanding the
next-order limit in that expansion.
 
In \cite{BradiesZeppieri}, Braides and Zeppieri studied the one-dimensional scalar-valued
setting in which both the potential and its wells may have jump
discontinuities. They analyzed several scaling regimes and several orders in
the asymptotic expansion by means of $\Gamma$-convergence.
 
Multiple scales were considered recently by Cristoferi and Pignatelli
in \cite{CriPig}, and by Pignatelli in~\cite{Pig}. The gradient flow of the energy in the regime
$\delta \ll \varepsilon^{3/2}$ was recently studied by the first two authors and Pignatelli in~\cite{CriGanPig}.
 
In~\cite{CriDel}, the first author and D'Elia considered one-dimensional
quasicrystalline materials in the regime $\varepsilon \ll \delta$. The
one-dimensional setting permits the treatment of vector-valued phase fields and more general potentials that need not have a multiplicative structure.
 
We next review the literature on oscillations in the singular-perturbation
term. Ansini, Braides, and Chiad\`o Piat investigated the asymptotic behavior
of the energy in all three regimes, under additional structural assumptions,
in~\cite{AnsBraChi1, AnsBraChi2}.
 
The stochastic homogenization of the corresponding static energies in
stationary ergodic media was studied by Morfe in~\cite{Mor}.Morfe and Wagner considered rapidly oscillating coefficients in both the
potential and the singular-perturbation term in~\cite{MorWag}, treating
multiplicative spatial dependence in the regime $\delta \ll \varepsilon$.
 
Finally, Dirr and Novaga studied rapidly oscillating coefficients that modify
the height of the wells in~\cite{DirLucNov2}. Related problems for fracture
energies in materials with microstructure were investigated by Bach, Marziani, and Zeppieri in \cite{BacMarZep}, and also with Esposito in \cite{Bach2022}, and \cite{BacMarZep22}.

	%%%%%%%%%%%%%%%%%%%%%%%%%%%%%%%%%%%%%%%%%%%%
	%%%%%%%%%%%%%%%%%%%%%%%%%%%%%%%%%%%%%%%%%%%%
	%%%%%%%%%%%%%%%%%%%%%%%%%%%%%%%%%%%%%%%%%%%%
	%%%%%%%%%%%%%%%%%%%%%%%%%%%%%%%%%%%%%%%%%%%%

	\section{Preliminaries}\label{sec:preliminaries}
	
	\subsection{Sets of finite perimeter}
	
	We recall the definition and some well-known facts concerning sets of finite perimeter. For more details, we refer the reader to \cite{AFP, EG, MaggiBook}.
	
	\begin{definition}
		Let $E\subset\R^N$be Lebesgue measurable with $|E|<\infty$, and let $A\subset\R^N$ be an open set.
		We say that $E$ has \emph{finite perimeter} in $A$ if
		\[
		P(E;A)\coloneqq\sup\left\{\, \int_E \mathrm{div}\varphi \,d x \,:\, \varphi\in C^1_c(A;\R^N)\,,\, \|\varphi\|_{L^\infty}\leq1  \,\right\}<\infty.
		\]
	\end{definition}
	
	\begin{remark}\label{rem:defvar}
		A measurable set $E\subset\R^N$ is a set of finite perimeter in $A$ if and only if $\chi_E\in BV(A)$, \emph{i.e.}, the distributional derivative $D\chi_E$ is a finite $\R^N$-- valued Radon measure in $A$, with
		\[
		\int_{\R^N} \varphi \,d D\chi_E=-\int_E \mathrm{div}\varphi \,d x
		\]
		for all $\varphi\in C^1_c(A;\R^N)$, and $|D\chi_E|(A)=P(E;A)$. In particular, the outer regularity property of Radon measures allows us to define the perimeter of a set $E\subset\R^N$ in a Borel set $D\subset\R^N$ as
		\[
		P(E;D)\coloneqq \inf\left\{ |D\chi_E|(U) \,:\, D\subset U, U \text{ open} \right\}.
		\]
	\end{remark}
	
	\begin{definition}\label{def:mun}
		Let $E \subset \R^N$ be a set of finite perimeter in an open set $A\subset\R^N$. We define $\partial^* E$, the \emph{reduced boundary} of $E$, as the set of points $x\in A \cap \text{supp}(D\chi_E)$ for which the limit
		\[
		\nu_E(x)\coloneqq -\lim_{r\to0}\frac{D\chi_E(x+rQ)}{|D\chi_E|(x+rQ)}
		\]
		exists and satisfies $|\nu_E(x)|=1$.
		The vector $\nu_E(x)$ is called the \emph{measure theoretic exterior normal} to $E$ at $x$.
	\end{definition}
	
	We now recall De Giorgi's structure theorem for sets of finite perimeter.
	
	\begin{theorem}\label{thm:DeGiorgi}
		Let $E \subset \R^N$ be a set of finite perimeter in an open set $A\subset\R^N$.
		Then
		\begin{itemize}
			\item[(i)] for all $x\in\partial^* E$ the set $E_r\coloneqq \frac{E-x}{r}$ converges in $L^1_{\mathrm{loc}}(\R^N)$ as $r\to0$ to the halfspace $H_{\nu_E(x)}:= \{y \in \R^N\;:\; y \cdot \nu_E(x)<0\}$;
			\item[(ii)] $D\chi_E=-\nu_E\,\hno\restr\partial^* E$. In particular, for every Borel set $B \subset A$
            $$P(E;B) = \hno(\partial^*E \cap B).$$
			\item[(iii)] the reduced boundary $\partial^* E$ is $\hno$-rectifiable, \emph{i.e.},
			there exist compact sets $K_i\subset\R^{N-1}$ and Lipschitz functions $f_i:\R^{N-1}\to\R^N$, $i\in\N$, such that
			\[
			\hno\left(\partial^* E\setminus\bigcup_{i=1}^\infty f_i(K_i)\right) = 0.
			\]
		\end{itemize}
	\end{theorem}

	%%%%%%%%%%%%%%%%%%%%%%%%%%%%%%%%%%%%%%%%%%%%
	%%%%%%%%%%%%%%%%%%%%%%%%%%%%%%%%%%%%%%%%%%%%
	%%%%%%%%%%%%%%%%%%%%%%%%%%%%%%%%%%%%%%%%%%%%
	%%%%%%%%%%%%%%%%%%%%%%%%%%%%%%%%%%%%%%%%%%%%

	\subsection{Plane-like minimizers}\label{sec:pre_plane}
	
	We recall the main properties of the plane-like minimizers studied in \cite{CaffaDeLa}.
	We start by introducing the class of relevant surface energies.
	
	\begin{definition}
		Let $f:\R^N\times\S^{N-1}\to\R$ be a Borel function.
		If $F\subset\R^N$ has locally finite perimeter in $\R^N$ and $B\subset\R^N$ is Borel, define
		\[
		\mathcal{I}_f(F;B)\coloneqq \int_{\partial^*F\cap B} f(x, \nu_F(x))\, \dhno(x).
		\]
	\end{definition}
	
	We now recall the notion of a minimizer with respect to its own boundary conditions.
	
	\begin{definition}
		We say that a set $E\subset\R^N$ of locally finite perimeter is a \emph{class $\mathcal{A}$ minimizer for $\mathcal{I}_f$}, if
		\[
		\mathcal{I}_f(E;B) \leq \mathcal{I}(F;B),
		\]
		for every bounded Borel set $B \subset \R^N$ and every set $F\subset\R^N$ of locally finite perimeter such that $E \triangle F\subset\subset B$.
	\end{definition}

	Next, we restrict our attention to a particular class of integrands for which it is possible to find a class $\mathcal{A}$ minimizer with additional properties.
	
	\begin{definition}
		Let $f: \R^N\times\R^{N}\to\R$, and $0<c_1\leq c_2<+\infty$.
		We say that $f\in\mathrm{BCQ}(c_1,c_2)$ if $f$ is continuous, $Q$-periodic in the first variable, positively one-homogeneous and convex in the second variable, and
		\[
		c_1|v|\leq f(x, v)\leq c_2|v|,
		\]
		for all $x\in\R^N$ and all $v\in\R^N$.
	\end{definition}
	
	Plane-like minimizers satisfy periodicity properties with respect to a special class of directions that we introduce below.
	In particular, we clarify terminology that is usually abused in the literature.
	
	\begin{definition}
		We define the set of \emph{rational directions} as
		\[
		\widetilde{\Q}^{N-1} \coloneqq \{ v\in\R^N \;:\; \exists\, \lambda\in(0,\infty) \text{ s.t. } \lambda v\in\Q^{N}\cap \S^{N-1} \}.
		\]
	\end{definition}
	
	\begin{remark}
		The above definition is relevant to address sets whose `normal to the boundary has rational coordinates'. Indeed, consider the set $v^\perp_-\subset\R^2$, where $v\coloneqq (1,1)$. One of its unit normals is $v/\sqrt{2}$, whose coordinates are not rational numbers. Nevertheless, this is a set that we would like to consider, because we need to use the periodicity of $y\mapsto W(y,p)$, for $p\in\R^d$, as well as of $E_\nu$ for $\nu\in\widetilde{\Q}^{N-1}$. In particular, note that $\Q^{N}\cap\S^{N-1}\subset\widetilde{\Q}^{N-1}$, since we can take $\lambda=1$.
	\end{remark}
	
	For the class of integrands introduced above, the following result was proved in \cite[Theorem 4.1]{CaffaDeLa}.
	
	\begin{theorem}\label{thm:Caffa}
		Let $f\in\mathrm{BCQ}(c_1,c_2)$.
		Then, there exists $M>0$ depending only on $c_1$ and $c_2$ with the following property: for each $\nu\in\S^{N-1}$ there is $E_\nu$, a class $\mathcal{A}$ minimizer of $\mathcal{I}_f$, satisfying
		\[
			\partial E_\nu \subset \{ x\in\R^N \,:\, |x\cdot \nu|\leq M \},
        \]
        \[
			\R^N\setminus E_\nu \subset \{ x\in\R^N \,:\, x\cdot \nu \geq M \},\quad\quad
			E_\nu \supset \{ x\in\R^N \,:\, x\cdot \nu \leq -M  \}.
		\]
		Finally, if $\nu\in\widetilde{\Q}^{N-1}$, there exist linearly independent vectors $v_1,\dots,v_{N-1}\in \nu^\perp_-$, and $T>0$ such that
		\[
		\ca_{E_\nu}(x+kT v_i) = \ca_{E_\nu}(x)
		\]
		for all $x\in \R^N$, all $k\in\N$, and all $i\in\{1,\dots,N-1\}$.
	\end{theorem}

    \begin{definition}
    A set $E_\nu\subset\R^N$ satisfying the properties of Theorem \ref{thm:Caffa} is called a \emph{plane-like minimizer} in the direction $\nu$ for $f$.
    \end{definition}

    We briefly recall the construction; for more details, we refer to \cite[Theorem 4.1]{CaffaDeLa}.
Fix $\nu\in\widetilde{\Q}^{N-1}$ and $M>0$, and let $\Lambda_\nu\coloneqq\{k\in\Z^N : k\cdot\nu=0\}$, which is a lattice of rank $N-1$ in $\nu^\perp$.
One minimizes the energy per period $\mathcal{I}_f(\,\cdot\,;\mathcal{C}_\nu)$, where $\mathcal{C}_\nu$ is a fundamental domain for $\Lambda_\nu$, among $\Lambda_\nu$-periodic sets $F$ satisfying
\begin{equation}\label{eq:constr}
	\{x\in\R^N : x\cdot \nu \leq -M \} \subset F \subset \{x\in\R^N : x\cdot \nu \leq M \}.
\end{equation}
Minimizers exist by the direct method, and, by the submodularity inequality $\mathcal{I}_f(F\cap G)+\mathcal{I}_f(F\cup G)\leq\mathcal{I}_f(F)+\mathcal{I}_f(G)$, the intersection $E_\nu$ of \emph{all} such minimizers is again a minimizer.
This minimality, together with the $\Z^N$-periodicity of $f$, yields the Birkhoff property $E_\nu+k\subset E_\nu$ for all $k\in\Z^N$ with $k\cdot\nu\leq0$, which, combined with density estimates, implies that $\partial E_\nu$ lies in a strip orthogonal to $\nu$ whose width depends only on $N$, $c_1$, and $c_2$, and not on $M$.
Thus, for $M$ large, the constraint \eqref{eq:constr} is not active, and $E_\nu$ is a class $\mathcal{A}$ minimizer for $\mathcal{I}_f$.
The case of a general $\nu\in\S^{N-1}$ follows by approximation with rational directions, thanks to the compactness of class $\mathcal{A}$ minimizers.
	
	We present some uniform perimeter bounds that will be useful later.
	For a proof, see \cite[Lemma 7.1]{CaffaDeLa}.
	
	\begin{proposition}\label{prop:unif_bound_perim}
		Let $f\in\mathrm{BCQ}(c_1,c_2)$.
		There exists $C>0$ depending only on $N, c_1$ and $c_2$, such that
		\[
		\p(E_\nu;B)\leq C r^{N-1}
		\]
		for any ball $B\subset\R^N$ with radius $r>0$, and for all $\nu\in\S^{N-1}$, where $E_\nu\subset\R^N$ is the plane-like minimizer given by Theorem \ref{thm:Caffa}.
	\end{proposition}
	
	In \cite[Section 10]{CaffaDeLa}, the authors studied the properties of the surface tension
	$\sigma_f:\S^{N-1}\to\R$ defined by
	\[
	\sigma_f(\nu) \coloneqq \lim_{T\to\infty} \frac{1}{T^{N-1}}
	\int_{\partial^* E_\nu \cap TQ_\nu} f(x, \nu_{E_\nu}(x))\,\dhno(x),
	\]
	where $E_\nu\subset \R^N$ is the plane-like minimizer for $\nu$, and $Q_\nu\subset\R^N$ is a unit cube with two sides orthogonal to $\nu$.
	In particular, they proved the result below.
	
	\begin{proposition}
		Let $f\in\mathrm{BCQ}(c_1,c_2)$. Then, the following hold:
		\begin{itemize}
			\item [(i)] For each $\nu\in\S^{N-1}$, the limit defining $\sigma_f(\nu)$ exists and is finite. Moreover, it is independent of the choice of the cube $Q_\nu$;
			\item [(ii)] The positively one-homogeneous extension of the function $\nu\mapsto \sigma_f(\nu)$ is convex and Lipschitz.
		\end{itemize}
	\end{proposition}
	
	The proof of the above statement can be found in \cite{CaffaDeLa}. In particular, the existence of the limit is proved in Proposition 10.1, the convexity in Lemma 10.2, and the Lipschitzianity in Proposition 10.3 of that paper.

	%%%%%%%%%%%%%%%%%%%%%%%%%%%%%%%%%%%%%%%%%%%%
	%%%%%%%%%%%%%%%%%%%%%%%%%%%%%%%%%%%%%%%%%%%%
	%%%%%%%%%%%%%%%%%%%%%%%%%%%%%%%%%%%%%%%%%%%%
	%%%%%%%%%%%%%%%%%%%%%%%%%%%%%%%%%%%%%%%%%%%%

	\section{Technical results}

	\subsection{Plane-like minimizers for the distance $\dd_W$}\label{sec:tech_plane}
	
	The goal of this subsection is to prove Proposition \ref{prop:pl}.
	We start by showing the existence of a plane-like minimizer $E_\nu$ satisfying (i) and (ii).
	This requires extending the theory of plane-like minimizers recalled in Section \ref{sec:pre_plane} to the case when the integrand is our lower semicontinuous degenerate geodesic distance $\dd_W$.
	A more general study of plane-like minimizers for lower semicontinuous integrands will be forthcoming.
	
	\begin{theorem}\label{thm:Caffa_lsc}
		Assume \ref{W1}-\ref{W5}.
		For each $\nu\in\S^{N-1}$ there exists a set $E_\nu\subset\R^N$ of locally finite perimeter in $\R^N$ such that the following hold:
		\begin{itemize}
			\item[(i)] For every open cube $D\subset\R^N$,
			\[
			\mathcal{I}_{\dd_W}(E_\nu, D) \leq \mathcal{I}_{\dd_W}(F, D),
			\]
			for all $F\subset\R^N$ with $F\triangle E_\nu\subset\subset D$;
			\item[(ii)] There exists $M>0$, independent of $\nu$, such that
			\[
				\partial^* E_\nu \subset \{ x\in\R^N \,:\, |x\cdot \nu|\leq M \},
            \]
            \[
				\R^N\setminus E_\nu \subset \{ x\in\R^N \,:\, x\cdot \nu \geq M \},\quad\quad
				E_\nu \supset \{ x\in\R^N \,:\, x\cdot \nu \leq -M  \};
			\]
            \item[(iii)] If $\nu\in\widetilde{\Q}^{N-1}$, then there exist linearly independent vectors $v_1,\dots,v_{N-1}\in \nu^\perp_-$ and $T>0$, with $T v_i\in\Z^N$, such that
    		\[
    		\ca_{E_\nu}(x+kT v_i) = \ca_{E_\nu}(x)
    		\]
    		for a.e. $x\in \R^N$, all $k\in\N$, and every $i\in\{1,\dots,N-1\}$;
    		\item[(iv)] There exists $C>0$, independent of $\nu$, such that
    		\[
    		\p(E_\nu;B) \leq Cr^{N-1},
    		\]
    		for every ball $B\subset\R^N$ with radius $r>0$, and for all $\nu\in\S^{N-1}$.
		\end{itemize}
	\end{theorem}
	
	\begin{proof}
    Fix $\nu\in\S^{N-1}$. Let $0<c_1<c_2<\infty$ be such that $c_1<\dd_W(x)< c_2$ for all $x\in\R^N$.
	The idea of the proof is to approximate $\dd_W\in \mathrm{BCQ}(c_1, c_2)$ with a sequence of continuous integrands $\{g_n\}_n\subset \mathrm{BCQ}(c_1, c_2)$ and pass to the limit in the corresponding plane-like minimizers to obtain the required set $E_\nu$.
		We first provide an explicit approximation, and then show that all of the required properties are satisfied.\\
		
  		\textbf{Step 1: Continuous approximation of $\dd_W$.}
		In this step, we will build a sequence $\{g_n\}_n\subset \mathrm{BCQ}(c_1, c_2)$ such that $g_n\to \dd_W$ pointwise.
		The specific construction of such a sequence will be fundamental for the other steps of the proof. We refer to Figure \ref{fig:gn_construction} for a pictorial explanation.

        \begin{center}
            \begin{figure}
                \centering
                \includegraphics[scale=1]{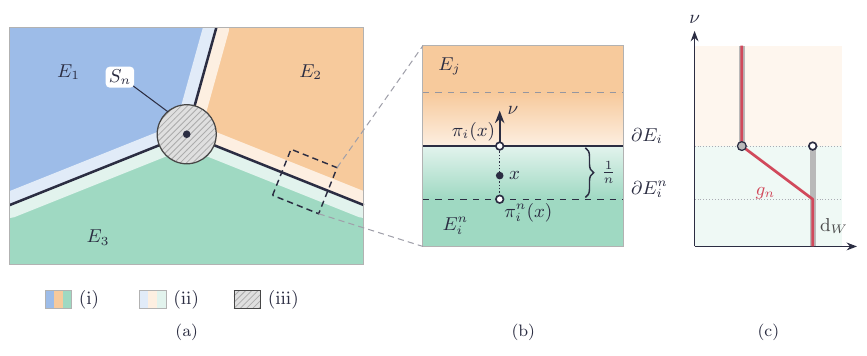}
                \caption{The construction of the approximating sequence carried out in Step 1. In (a), the sets $S_n$ and $G_i$'s. In (b), the definition of the projections on $\partial G_i$ and on $\partial G_i^n$. In (c), the convex combination used to define $g_n$.}
                \label{fig:gn_construction}
            \end{figure}
        \end{center}
        
		With an abuse of notation, we denote by $G_i$ the set obtained by taking the union of all translated copies of $G_i$ by elements of $\Z^N$ (recall assumption \ref{W4}).
		For $i\in\{1,\dots, k\}$ and $n\in\N$, we define
		\[
		G_i^n \coloneqq \left\{ x\in G_i : \mathrm{dist}(x,\partial G_i) \geq \frac{1}{n} \right\}.
		\]
        We denote by $S\subset \R^N$ the singular set of $\cup_{i=1}^k\partial G_i$, i.e., the set of points $x\in\R^N$ such that there exists three distinct indexes $i,j,r\in\{1,\dots, k\}$ such that $x\in \partial G_i\cap \partial G_j \cap \partial G_r$.
        For $\theta>0$, set
		\[
		S_n \coloneqq \overline{\bigcup_{x\in S} B\left(x, \frac{\theta}{n} \right) }.
		\]
		Since $\partial G_i$ is a polyhedral set, there exist $\bar{n}\in\N$ and $\theta>0$ such that, for each $i\in\{1,\dots, k\}$ and $n\geq\bar{n}$, the following holds: for all $x\in G_i\setminus (G^n_i \cup S_n)$, there exist a unique point $\pi_i(x)\in \partial G_i$ and a unique point $\pi_i^n\in \partial G_i^n$ such that
		\[
		x = \pi_i(x) - \mathrm{dist}(x,\partial G_i)\nu_{\partial G_i}(\pi_i(x)),
		\]
        and
        \[
        x = \pi_i^n(x) + (1- n\,\mathrm{dist}(x,\partial G_i))\nu_{\partial G_i}(\pi_i(x)),
        \]
		where $\nu_{\partial G_i}(\pi_i(x))$ is the outer normal to $G_i$ at $\pi_i(x)$, and
        \begin{equation}\label{eq:pi_in}
        \pi_i^n(x) \coloneqq  \pi_i(x) - \frac{1}{n}\nu_{\partial G_i}(\pi_i(x)).
        \end{equation}
        Namely, $\pi_i(x)$ is the orthogonal projection of $x$ on $\partial G_i$, and $\pi_i^n(x)$ is the orthogonal projection of $x$ on $\partial G_i^n$.
		We now introduce our approximating sequence.
		For $n\in\N$, define $g_n:\R^N\to\R$ as follows:
		\begin{itemize}
			\item[(i)] If $x\in \cup_{i=1}^k G_i^n$, we set $g_n(x)\coloneqq \dd_W(x)$,
			\item[(ii)] If $x\in G_i\setminus (G^n_i \cup S_n)$, we define
			\[
			g_n(x)\coloneqq n\,\mathrm{dist}(x,\partial G_i)
			\,\dd_W\left(\pi_i^n(x) \right)
			+(1- n\,\mathrm{dist}(x,\partial G_i)) \dd_W(\pi_i(x)),
			\]
            namely a convex combination between $\dd_W\left(\pi_i^n(x) \right)$ and $\dd_W(\pi_i(x))$;
			\item[(iii)] A continuous extension in $S_n$ that is bounded below and above by $c_1$ and $c_2$, respectively.
		\end{itemize}
        In particular, using our assumption on the potential $W$ (see Remark \ref{rem:writing_dW}), it holds that
        \begin{equation}\label{eq:dW_fi}
        g_n(x) = \int_a^b 2\sqrt{\widetilde{W}(s)}\dd s\left[n\,\mathrm{dist}(x,\partial G_i)
			\sqrt{f_i\left(\pi_i^n(x) \right)}
			+(1- n\,\mathrm{dist}(x,\partial G_i)) \sqrt{f_i(\pi_i(x))}
            \right],
        \end{equation}
        for all $x\in G_i\setminus (G^n_i \cup S_n)$.
        This yields that the function $g_n$ is continuous.
        Note that, for all $n\geq \bar{n}$, the function $g_n$ is $Q$-periodic and belongs to $BCQ(c_1,c_2)$. Finally, since
		\begin{equation}\label{eq:dW_gn}
		g_n = \dd_W \quad\text{ on }\quad \bigcup_{i=1}^k (G_i^n \cup \partial G_i)\setminus S_n,
		\end{equation}
        we get that $g_n(x)\to \dd_W(x)$ for each $x\in\R^N\setminus S$.
    	We remark that, in general, the sequence $\{g_n\}_n$ is not monotone. Nevertheless, this will not be a problem for us, since we will be able to obtain a uniform control on the quantity $|\dd_W - g_n|$ thanks to the specific construction of the function $g_n$.\\
		
		\textbf{Step 2: Existence of the set $E_\nu$ and geometric properties.}
		In view of Theorem \ref{thm:Caffa}, there exists a class $\mathcal{A}$ minimizer $E^n_\nu\subset\R^N$ for $\mathcal{I}_{g_n}$ such that
		\[
			\partial^* E^n_\nu \subset \{ x\in\R^N \,:\, |x\cdot \nu|\leq M \},
        \]
        \[
			\R^N\setminus E^n_\nu \subset \{ x\in\R^N \,:\, x\cdot \nu \geq M \},\quad\quad
			E^n_\nu \supset \{ x\in\R^N \,:\, x\cdot \nu \leq -M  \},
		\]
		where the constant $M\in(0,\infty)$ depends only on $c_1$ and $c_2$.
		In particular, if $\nu\in\widetilde{\Q}^{N-1}$, then the set $E^n_\nu$ is $TQ$-periodic, for some $T>0$ that depends only on $\nu$.
		Moreover, from Proposition \ref{prop:unif_bound_perim}, we get that there exists $C>0$ depending only on $c_1$ and $c_2$ such that
		\begin{equation}\label{eq:E_n_per_bound}
			\p(E^n_\nu;B)\leq C,
		\end{equation}
		for every ball $B\subset\R^N$ with radius one, and for all $n\in\N$.
		
		Using a diagonal argument, we get the existence of a set $E_\nu\subset\R^N$ such that (up to a not relabeled subsequence) $\ca_{E^n_\nu}\to \ca_{E_\nu}$ locally in $L^1(\R^N)$.

        We now show that the set $E_\nu$ satisfies (ii), (iii), and (iv).
		Using the properties of the sets $E^n_\nu$, and the local $L^1$ convergence of their characteristic functions to $\ca_{E_\nu}$, we get that (ii) holds with the same constant $M$ as above.
        
		Moreover, let $\nu\in\widetilde{\Q}^{N-1}$. Then, there exists $T>0$ such that, for each $n\in\N$, the set $E^n_\nu$ is $TQ$-periodic.
		Therefore, this property is also inherited by the set $E_\nu$, which shows (iii).
		
		Let us prove (iv). Let $C>0$ be the constant provided by Proposition \ref{prop:unif_bound_perim}.
		Using the lower semi-continuity of the perimeter, we get that
		\begin{equation}\label{eq:per_bound_E_nu}
			\p(E_\nu;B) \leq \liminf_{n\to\infty} \p(E^n_\nu;B) \leq Cr^{N-1},
		\end{equation}
		for any ball $B\subset\R^N$ with radius $r>0$.\\

		\textbf{Step 3: Minimality property.}
        We now want to prove the validity of (i).
		  Let $D\subset\R^N$ be an open cube, and let $F\subset\R^N$ be a set with locally finite perimeter such that $F\triangle E_\nu \subset\subset D$.
		We claim that
		\begin{equation}\label{eq:min_E_nu}
			\mathcal{I}_{\dd_W}(E_\nu; D) \leq \mathcal{I}_{\dd_W}(F; D).
		\end{equation}
		The idea is to modify the boundary conditions for the test set $F$, use the minimality of $E^{n}_\nu$, and pass to the limit in that inequality.
		Using the fact that $\ca_{E^n_\nu}\to \ca_{E_\nu}$ locally in $L^1(\R^N)$, it is possible to find an increasing sequence $\{\lambda_n\}_{n}\subset(0,1)$ with $\lambda_n\to 1$, such that
        \begin{equation}\label{eq:integral_boundary_0}
			\hno(\partial^*E_\nu\cap (\partial (\lambda_n D))=0,
		\end{equation}
        and
        \begin{equation}\label{eq:integral_boundary}
			\hno(\partial^*E_\nu^n \cap D\setminus \lambda_n D)
			\leq \frac{1}{n},
		\end{equation}
		for all $n\in\N$.
		Define, for $n\in\N$, the set
		\[
		F_n \coloneqq (F\cap \lambda_n D) \cup (E^{n}_\nu\setminus \lambda_n D).
		\]
		Note that the set $F_n$ is of locally finite perimeter in $\R^N$, and that $F_n\triangle E_\nu^{n}\subset\subset D$.
		Therefore, by the minimality of $E^{n}_\nu$, we get that
		\begin{equation}\label{eq:min_E_nu_n}
			\mathcal{I}_{g_{n}}(E^{n}_\nu, D)
			\leq \mathcal{I}_{g_{n}}(F_n, D).
		\end{equation}
		We want to take the liminf of both sides of this inequality to obtain \eqref{eq:min_E_nu}.\\
		
		\textbf{Step 3.1.}
		We first consider the left-hand side of \ref{eq:min_E_nu_n}.
        We claim that
        \[
        \liminf_{n\to\infty}\mathcal{I}_{g_{n}}(E^{n}_\nu, D) \geq \mathcal{I}_{\dd_W}(E_\nu, D).
        \]
        Note that in the above limit both the densities $g_{n}$ and the sets $E^{n}_\nu$ depend on $n$.
		We have that
		\begin{align*}
			\liminf_{n\to\infty}\mathcal{I}_{g_{n}}(E^{n}_\nu, D)
			&\geq 
			\liminf_{n\to\infty}\mathcal{I}_{\dd_W}(E^{n}_\nu, D)
			+ \liminf_{n\to\infty}\left[\mathcal{I}_{g_{n}}(E^{n}_\nu, D) - \mathcal{I}_{\dd_W}(E^{n}_\nu, D) \right]\\
			&\geq \mathcal{I}_{\dd_W}(E_\nu, D)
			+ \liminf_{n\to\infty}\left[\mathcal{I}_{g_{n}}(E^{n}_\nu, D) - \mathcal{I}_{\dd_W}(E^{n}_\nu, D) \right],
		\end{align*}
		where in the last step we used Reshetnyak's lower semi-continuity Theorem (see, for instance, \cite[Theorem 2.38]{AFP}).
		We now claim that
		\begin{equation}\label{eq:reminder_to_zero}
			\liminf_{n\to\infty}\left[\mathcal{I}_{g_{n}}(E^{n}_\nu, D) - \mathcal{I}_{\dd_W}(E^{n}_\nu, D) \right] \geq 0.
		\end{equation}
		Here, the particular properties of the approximating sequence $\{g_{n}\}_n$ play a fundamental role.
		Using \eqref{eq:dW_gn}, we get
		\begin{align}\label{eq:estimate_g_n}
			\mathcal{I}_{g_{n}}(E^{n}_\nu, D) - \mathcal{I}_{\dd_W}(E^{n}_\nu, D) &=
			\sum_{i=1}^k \int_{D\cap \partial^*E_\nu^{n}\cap G_i\setminus(G_i^{n}\cup S_{n})} [g_{n}(x) - \dd_W(x)] \dhno(x) \nonumber\\
			&\hspace{2cm} + \int_{D\cap \partial^*E^{n}_\nu\cap \overline{S_{n}}} [g_{n}(x) - \dd_W(x)] \dhno(x).
		\end{align}
		We consider each term on the right-hand side of the above equation separately.
        First, consider the second term on the right-hand side of \eqref{eq:estimate_g_n}.
		Using the fact that \\$c_1\leq g_n, \dd_W\leq c_2$, we have that
		\[
		\int_{D\cap \partial^* E^{n}_\nu\cap \overline{S_{n}}} [g_{n}(x) - \dd_W(x)] \dhno(x)
		\leq C \,\p(E^{n}_\nu; D\cap \overline{S_{n}})
		\leq C \left( \frac{1}{n} \right)^{N-1},
		\]
		where, in the last step, we used the estimate \eqref{eq:per_bound_E_nu} together with the fact that the singular set $S$ is compact.
        Thus,
		\begin{equation}\label{eq:second_estimate_g_n}
			\lim_{n\to\infty} \int_{D\cap \partial^*E^{n}_\nu\cap \overline{S_{n}}} [g_{n}(x) - \dd_W(x)] \dhno(x) = 0.
		\end{equation}
        
		For the former term on the right-hand side of \eqref{eq:estimate_g_n}, we argue as follows.
		Fix $\eta>0$. Using \eqref{eq:dW_fi} together with the continuity of each $f_i$ on $\overline{G}_i$, we get that there exists $\overline{s}\in\N$ such that, for all $s\geq\overline{s}$ it holds that
		\[
		|f_i(x) - f_i(\pi_i(x))| \leq \eta,\quad\quad\quad
		\left|f_i(x) - f_i\left(\pi^n_i(x)\right) \right| \leq \eta,
		\]
		for all $i\in\{1,\dots,k\}$, and for each $x\in G_i\setminus(G_i^{n}\cup S_{n})$, where $\pi^n_i(x)$ is defined in \eqref{eq:pi_in}.
		We now consider two cases.
		Assume that $x\in G_i\setminus(G_i^{n}\cup S_{n})$ is such that
		$\dd_W(\pi_i(x)) = f_i(\pi_i(x))$. Then, we have that
		\begin{equation}\label{eq:cont_1}
		|f_i(x) - f_i(\pi_i(x))| \leq \eta,\quad\quad
		\left|f_i(x) - f_i\left(\pi^n_i(x)\right) \right| \leq \eta.
		\end{equation}
		The other case is when $x\in G_i\setminus(G_i^{n}\cup S_{n})$ is such that
		$\dd_W(\pi_i(x)) = f_j(\pi_i(x)) < f_i(\pi_i(x))$, for some $j\in\{1,\dots, k\}$. The continuity of $f_i$ on $\overline{G}_i$ together with the lower bound on $f_i$ and $f_j$ on $\partial G_i\cap \partial G_j$ ensured by \ref{W5} yield the existence of $\bar{n}\in\N$ such that, for all $n\geq\bar{n}$ it holds that
		\begin{equation}\label{eq:cont_2}
		\dd_W(\pi_i(x)) < f_i(\pi_i(x) + t \nu_i(x)),
		\end{equation}
		for all $t\in[0,1/n]$.
		Using \eqref{eq:cont_1}, and \eqref{eq:cont_2}, we obtain
		\begin{align*}
		&\sum_{i=1}^k \int_{D\cap \partial^* E_\nu^{n}\cap G_i\setminus(G_i^{n}\cup S_{n})} [g_{n}(x) - \dd_W(x)] \dhno(x) \\
        &\hspace{4cm}\geq -\eta \sum_{i=1}^k \p(E_\nu^{n}; D\cap G_i\setminus G_i^{n}) \\
		&\hspace{4cm}\geq -C \eta,
		\end{align*}
		where the last step follows by \eqref{eq:per_bound_E_nu}.
		Using the arbitrariness of $\eta>0$, we get that
		\begin{equation}\label{eq:first_estimate_g_n}
			\liminf_{n\to\infty} \sum_{i=1}^k \int_{D\cap \partial^* E_\nu^{n}\cap G_i\setminus(G_i^{n}\cup S_{n})} [g_{n}(x) - \dd_W(x)] \dhno(x) \geq 0.
		\end{equation}
		From \eqref{eq:first_estimate_g_n} and \eqref{eq:second_estimate_g_n}, we get \eqref{eq:reminder_to_zero}.\\
		
		\textbf{Step 3.2.}
		We now deal with the right-hand side of \ref{eq:min_E_nu_n}.
        We claim that
        \[
        \lim_{n\to\infty} \mathcal{I}_{g_{n}}(F_n, D) = \mathcal{I}_{\dd_W}(F, D).
        \]
		We write
		\begin{align}\label{eq:term_F}
			\mathcal{I}_{g_{n}}(F_n, D) & = \mathcal{I}_{\dd_W}(F_n, D)
			+ [\mathcal{I}_{g_{n}}(F_n, D) - \mathcal{I}_{\dd_W}(F_n, D)] \nonumber \\
			& = \mathcal{I}_{\dd_W}(F, \lambda_n D)
			  + \mathcal{I}_{\dd_W}(F_n, D\setminus \lambda_n D) + [\mathcal{I}_{g_{n}}(F_n, D) - \mathcal{I}_{\dd_W}(F_n, D)].
		\end{align}
        We study the asymptotic behavior of each term on the right-hand side of \eqref{eq:term_F} separately.
		The continuity of the measure $B\mapsto \mathcal{I}_{\dd_W}(F, B)$ with respect to increasing sequences of sets gives us that
		\[
		\lim_{n\to\infty} \mathcal{I}_{\dd_W}(F, \lambda_n D) = \mathcal{I}_{\dd_W}(F, D),
		\]
		since $\lambda_n D$ is increasingly converging to the set $D$ as $n\to\infty$.

        For the second term on the right-hand side of \eqref{eq:term_F}, we argue as follows.
        Denote by $\widetilde{\ca}_{E_\nu}$ and $\widetilde{\ca}_{E_\nu^n}$ the traces of $\ca_{E_\nu}$ and $\ca_{E_\nu^n}$ on $\partial(\lambda_n D)$, respectively.
        Then, using \eqref{eq:integral_boundary_0}, we can write
		  \begin{align}\label{eq:boundary_term_zero}
		 	\mathcal{I}_{\dd_W}(F_n, D\setminus \lambda_n D) &= \int_{\partial(\lambda_n D)} |\widetilde{\ca}_{E_\nu}(x) - \widetilde{\ca}_{E_\nu^n}(x)| \dd_W(x) \dhno(x)
                + \mathcal{I}_{\dd_W}(E_\nu^n, D\setminus \overline{\lambda_n D}) \nonumber \\
            &= \mathcal{I}_{\dd_W}(E_\nu^n, D\setminus \lambda_n D) \nonumber \\
            &\leq C \hno(\partial^*E_\nu^n\cap D\setminus \lambda_n D) \nonumber \\
            &\leq \frac{C}{n},
        \end{align}
        where in the last step we used the boundness of $\dd_W$ together with \eqref{eq:integral_boundary}.
		
		We are now left with showing that
		\[
		\lim_{n\to\infty} [\mathcal{I}_{g_{n}}(F_n, D) - \mathcal{I}_{\dd_W}(F_n, D)] = 0.
		\]
		We write
		\begin{align*}
			\mathcal{I}_{g_{n}}(F_n, D) - \mathcal{I}_{\dd_W}(F_n, D)
			&= [\mathcal{I}_{g_{n}}(F, \lambda_n D)
			- \mathcal{I}_{\dd_W}(F, \lambda_n D)]\\
			&\hspace{1cm}+ [\mathcal{I}_{g_{n}}(E_\nu^{n}, D\setminus \lambda_n D)
			- \mathcal{I}_{\dd_W}(E_\nu^{n}, D\setminus \lambda_n D)].
		\end{align*}
        We prove that each term on the right-hand side is infinitesimal as $n\to\infty$.
        The latter vanishes by using the same argument that led to \eqref{eq:boundary_term_zero}, since the functions $g_{n}$ are uniformly bounded by construction.
		For the former term on the right-hand side, we involve a similar argument to that used in Step 3.1. In view of \eqref{eq:dW_gn}, we write 
		\begin{align*}
			|\mathcal{I}_{g_{n}}(F, \lambda_n D)
			- \mathcal{I}_{\dd_W}(F, \lambda_n D)|
			&\leq
			\sum_{i=1}^k \int_{D\cap\partial^*F\cap G_i\setminus(G_i^{n}\cup S_{n})} [g_{n}(x) - \dd_W(x)] \dhno(x) \nonumber\\
			&\hspace{2cm} + \int_{D\cap\partial^*F\cap \overline{S_{n}}} [g_{n}(x) - \dd_W(x)] \dhno(x).
		\end{align*}
		The second term on the right-hand side can be estimated as in \eqref{eq:second_estimate_g_n}.
		For the first term, note that $D\cap G_i\setminus(G_i^{n}\cup S_{n})\to \emptyset$ monotonically. Thus, the continuity of the finite measure $\hno\restr(\partial^*F\cap D)$ yields that
		\[
		\lim_{n\to\infty} \sum_{i=1}^k \int_{D\cap\partial^*F\cap G_i\setminus(G_i^{n}\cup S_{n})} [g_{n}(x) - \dd_W(x)] \dhno(x) = 0.
		\]
		This asserts \eqref{eq:min_E_nu} and concludes the proof.
	\end{proof}
	
	We now study the well-posedness and regularity properties of the surface energy density
	\[
	\sigma_{\dd_W}(\nu)\coloneqq \lim_{T\to\infty} \frac{1}{T^{N-1}}
	\int_{\partial^* E_\nu \cap TQ_\nu} \dd_W(x)\,\dhno(x)
	= \lim_{T\to\infty} \frac{1}{T^{N-1}} \mathcal{I}_f(E_\nu; TQ_\nu),
	\]
	where $E_\nu\subset\R^N$ is a plane-like minimizer in the direction $\nu$ for $\mathcal{I}_{\dd_W}$, and $Q_\nu\subset\R^N$ is a unit cube with two faces orthogonal to $\nu$.
	
	\begin{proposition}\label{prop:prop_wide_sigma}
		The following hold:
		\begin{itemize}
			\item [(i)] For every $\nu\in\S^{N-1}$, the limit defining $\sigma_{\dd_W}(\nu)$ exists and is finite. Moreover, it is independent of the choice of the cube $Q_\nu$;
			\item [(ii)] The positively one-homogeneous extension of the function $\nu\mapsto \sigma_{\dd_W}(\nu)$ is convex, Lipschitz continuous, and even.
		\end{itemize}
	\end{proposition}
	
	\begin{proof}
		\textbf{Step 1: Proof of (i).} This follows by using the same sub-additivity argument in \cite[Proposition 10.1]{CaffaDeLa}, since it only requires the periodicity of the function $\dd_W$.\\
		
		\textbf{Step 2: Proof of (ii).} The convexity of the positively one-homogeneous extension of $\sigma_{\dd_W}$ follows by using the same argument in \cite[Lemma 10.2]{CaffaDeLa}, since it only requires a geometric construction that is independent of the function $\dd_W$.
		The Lipschitz property of $\sigma_{\dd_W}$ is a consequence of the fact that any sublinear convex function is Lipschitz continuous.
	\end{proof}
	
	We now show that the half-space $\nu^\perp_-\coloneqq \{ x\in\R^N : x\cdot\nu\leq 0 \}$ may be imposed as boundary datum in the cell problem. This is more in line with the interpretation of $\sigma_{\dd_W}(\nu)$ as the limiting surface energy density issuing from a classical cell formula.
	
	\begin{proposition}\label{prop:cell_plane-like}
		For every $\nu\in\S^{N-1}$,
		\[
		\sigma_{\dd_W}(\nu) = \lim_{T\to\infty} \frac{1}{T^{N-1}}
		\inf\left\{ \mathcal{I}_{\dd_W}(F; TQ_\nu)
		\,:\,  F\triangle \nu^\perp_- \subset\subset TQ_\nu  \right\}.
		\]
	\end{proposition}
	
	\begin{proof}
		Fix $\nu\in\S^{N-1}$.
        We claim that
        \[
        \sigma_{\dd_W}(\nu) \leq \lim_{T\to\infty} \frac{1}{T^{N-1}}
		\inf\left\{ \mathcal{I}_{\dd_W}(F; TQ_\nu)
		\,:\,  F\triangle \nu^\perp_- \subset\subset TQ_\nu  \right\}.
        \]
		Let $T>0$.
		Let $F_T\subset \R^N$ be a solution to the minimization problem
		\[
		\inf\left\{ \mathcal{I}_{\dd_W}(F_T; TQ_\nu)
		\,:\,  F\triangle \nu^\perp_- \subset\subset TQ_\nu  \right\}.
		\]
        Let $E_\nu\subset\R^N$ be the set given by Theorem \ref{thm:Caffa_lsc}.
		Define
		\[
		G\coloneqq (F_T\cap T Q_\nu) \,\cup\, (E_\nu\setminus TQ_\nu).
		\]
        We want to estimate
        \[
        \mathcal{I}_{\dd_W}(G; (T+1)Q_\nu).
        \]
		Note that $G\triangle E_\nu\subset\subset (T+1)Q_\nu$.
        Thus, the minimality of $E_\nu$, yields
		\begin{align}\label{eq:est_energy_E_nu}
		\mathcal{I}_{\dd_W}(E_\nu; (T+1)Q_\nu)
        &\leq \mathcal{I}_{\dd_W}(G; (T+1)Q_\nu) \nonumber \\
		&= \mathcal{I}_{\dd_W}(F_T; TQ_\nu) +
		\mathcal{I}_{\dd_W}(G; (T+1)Q_\nu\setminus TQ_\nu).
		\end{align}
        We want to show that
        \begin{equation}\label{eq:est_boundary_term_gluing}
        \lim_{T\to\infty} \frac{1}{T^{N-1}}\mathcal{I}_{\dd_W}(G; (T+1)Q_\nu\setminus TQ_\nu) = 0.
        \end{equation}
		Indeed, from (ii) of Theorem \ref{thm:Caffa_lsc} we have that
        \[
        G\cap (T+1)Q_\nu\setminus TQ_\nu \subset \{ x\in\R^N \,:\, |x\cdot \nu|\leq M \}\cap (T+1)Q_\nu\setminus TQ_\nu.
        \]
        Without loss of generality, we can assume $M\geq2\sqrt{N}$.
        Then, the set on the right-hand side can be covered by $2M T^{N-2}$ cubes.
        Thus, (iv) of Theorem \ref{thm:Caffa_lsc} yields that
		\[
		\hno(\partial^*G \cap (T+1)Q_\nu\setminus TQ_\nu) \leq C T^{N-2},
		\]
        for some constant $C>0$ independent of $T$.
		  Using the fact that the function $\dd_W$ is bounded, we get that
		\[
		\mathcal{I}_{\dd_W}(G; (T+1)Q_\nu\setminus TQ_\nu) \leq C T^{N-2},
		\]
		for some constant $C>0$ independent of $T>0$. Since $N\geq 2$, this proves \eqref{eq:est_boundary_term_gluing}.
		Therefore, from \eqref{eq:est_energy_E_nu} and \eqref{eq:est_boundary_term_gluing}, we conclude that
		\begin{align*}
			\sigma_{\dd_W}(\nu) &= \lim_{T\to\infty}\frac{1}{(T+1)^{N-1}}\mathcal{I}_{\dd_W}(E_\nu; (T+1)Q_\nu) \\
			&\leq \liminf_{T\to\infty}\frac{1}{(T+1)^{N-1}} \mathcal{I}_{\dd_W}(F_T; TQ_\nu) \\
			&= \liminf_{T\to\infty}\frac{1}{T^{N-1}} \mathcal{I}_{\dd_W}(F_T; TQ_\nu).
		\end{align*}
        
        Using a similar argument, we can show that
        \[
        \limsup_{T\to\infty}\frac{1}{T^{N-1}} \mathcal{I}_{\dd_W}(F_T; TQ_\nu)
            \leq \sigma_{\dd_W}(\nu),
        \]
        proving the desired claim.
	\end{proof}

	%%%%%%%%%%%%%%%%%%%%%%%%%%%%%%%%%%%%%%%%%%%%%%%%%
	%%%%%%%%%%%%%%%%%%%%%%%%%%%%%%%%%%%%%%%%%%%%%%%%%
	%%%%%%%%%%%%%%%%%%%%%%%%%%%%%%%%%%%%%%%%%%%%%%%%%
	%%%%%%%%%%%%%%%%%%%%%%%%%%%%%%%%%%%%%%%%%%%%%%%%%

	\subsection{A De Giorgi type slicing lemma}\label{sec:de_Giorgli_slicing}
	
	We now prove a variant of the De Giorgi slicing lemma, which is the core estimate in the liminf inequality. It is similar to Lemma 3.1 in \cite{CriFonHagPop}; however, we have to be more careful with our choice of parameters in the proof.\\

    We begin by introducing a mollified blow-up profile and its properties.
	
	\begin{definition}
		Let $\nu\in\S^{N-1}$.
		We define the two phase limit $u_{\nu}:\R^N\to \R$ as
		\[u_{\nu}(x)\coloneqq
		\left\{ \begin{array}{ll}
			a & \text{ if } x\cdot\nu\geq 0,\\
			b & \text{ if } x\cdot\nu< 0.    
		\end{array} \right.
		\]
		
		Let $\rho\in C_c^\infty(B(0,1))$ be a standard mollifier with
		\(\int_{\mathbb R^N}\rho\,dx=1\).  For $\eta>0$, set
		\begin{equation} \label{eq:mollified-profile}
			\widetilde u_{\eta,\nu}:=\rho_\eta*u_{\nu}\quad \text{with} \quad \rho_\eta(x):=\frac{1}{\eta^N}\rho\left(\frac{x}{\eta}\right)
		\end{equation}
	\end{definition}
	
	\begin{remark}
		Young's convolution inequality gives \begin{equation}\label{eq:mollified_profile_der_bd}
			\|\nabla \widetilde u_{\eta,\nu}\|_\infty \leq \frac{C}{\eta} \quad \text{and} \quad \mathrm{supp}\left(\nabla \widetilde{u}_{\eta,\nu}\right) \subset \{x : |x \cdot \nu| \leq \eta\}.
		\end{equation}
	\end{remark}
	
	\begin{proposition}\label{prop:slicing}
		Let $\nu\in\S^{N-1}$, and let $Q_\nu\subset\R^N$ be a unit cube centered at the origin with two faces orthogonal to $\nu$. Let $Q_\nu^s$ be the open cube of side length $s<1$, centered at the origin, with two faces orthogonal to $\nu$.
		Let $\{u_n\}_n \subset W^{1,2}(Q_\nu)\cap L^\infty(Q_\nu)$ be such that $u_n \to u_\nu$ strongly in $L^1(Q_\nu)$ and $\sup_n \|u_n\|_\infty < + \infty$.
		Then, there exists a sequence $\{v_n\}_n \subset W^{1,2}(Q_\nu)\cap L^\infty(Q_\nu)$ satisfying the following:
		\begin{itemize}
			\item[(i)] $v_n \to u_\nu$ strongly in $L^1(Q_\nu)$;
			\item[(ii)] 
			\begin{align*}
			&\limsup_{n\to\infty} \int_{Q_\nu^s}
				\left[\frac{1}{\e_n} W\!\left( \frac{x}{\delta_n}, u_n(x) \right) + \e_n|\nabla u_n(x)|^2\right]\,dx \\
				&\geq \limsup_{n\to\infty}\int_{Q_\nu}
				\left[\frac{1}{\e_n} W\!\left( \frac{x}{\delta_n}, v_n(x) \right) + \e_n|\nabla v_n(x)|^2\right] \,dx
				- C(1-s^{N-1}),
			\end{align*}
            where the constant $C$ is independent of $n$ and $s$;
			\item[(iii)] $v_n = \tilde{u}_{\e_n,\nu}$ on $Q_\nu \setminus Q_\nu^s$.
		\end{itemize}
	\end{proposition}
	
	\begin{proof}
        Without loss of generality, we assume that 
        \[
        \limsup_{n\to\infty} \int_{Q_\nu^s}
				\left[\frac{1}{\e_n} W\!\left( \frac{x}{\delta_n}, u_n(x) \right) + \e_n|\nabla u_n(x)|^2\right]\,dx \leq C,
        \]
        as otherwise, taking $v_n:= \tilde{u}_{\e_n,\nu}$ satisfies the theorem statement.
        
		Let $\alpha,\beta ,\eta >0$ be sufficiently small parameters to be chosen later with $\beta\leq\alpha$ and $2(\alpha+\eta)<s$.
		Consider the boundary layer
		\begin{equation*}
			Q_{\nu,\alpha}^s := \{\,x\in Q_\nu^s : d(x,\partial Q_\nu^s)<\alpha\,\}.
		\end{equation*}
		Note that by definition of $Q_{\nu,\alpha}^s$, we have
		\begin{align}
			\leb{Q_{\nu,\alpha}^s}= \left[s^N-(s-2\alpha)^{N}\right]
			&=\; 2N s^{N-1}\alpha + o(\alpha)\leq C_N \alpha, \label{eq:boundary_layer_measure_cutoff}\\
			\leb{Q_{\nu,\alpha}^s\cap\{\,|x\cdot\nu|\leq \eta\,\}}
			&= 2\eta\left[s^{N-1}-(s-2\alpha)^{N-1}\right] \nonumber\\  \label{eq:boundary_layer_measure_alpha}
			&=4(N-1)\eta s^{N-2}\alpha +2 \eta o(\alpha)\leq C_N \eta\alpha.\\
			\label{eq:boundary_layer_measure_s}
			\leb{(Q_{\nu}\setminus Q_{\nu}^s) \cap\{\,|x\cdot\nu|\leq \eta\,\}}
			&= 2\eta\left[1-s^{N-1}\right].
		\end{align}
		
		Divide $Q_{\nu,\alpha}^s$ into $M := \ceil{\alpha/\beta}$ layers, so that 
		\begin{equation}\label{eq:slicing-alpha-M-beta}
			\alpha \leq M \beta.
		\end{equation}
		Denote the $i$-th layer by $L_i$.
		Consider a cutoff function $\varphi_i \in C_c^\infty(Q_\nu)$ such that
		\begin{equation}\label{eq:slicing-cutoff-bound}
			0\leq \varphi_i\leq 1, \qquad  \|\nabla \varphi_i\|_\infty \leq \frac{C}{\beta},
		\end{equation}
		which transitions from $1$ to $0$ in the layer $L_i$, i.e.,
		\begin{equation*}
			\varphi_i(x) =
			\left\{
			\begin{array}{ll}
				1 & \text{ if } x\in Q_\nu^{s-2\alpha}\cup \left(\cup_{j=1}^{i-1} L_j\right),\\
				0 & \text{ if } x\in (Q_\nu \setminus Q_\nu^s) \cup \left(\cup_{j=i+1}^{M} L_j\right).
			\end{array}
			\right.
		\end{equation*} 
		Now, define the function
		\begin{equation*}
			v^{i}_n(x) \coloneqq \varphi_i(x) u_n(x) + (1-\varphi_i(x)) \tilde{u}_{\eta,\nu}(x).
		\end{equation*}
		with
		\begin{equation}\label{eq:slicing-grad-vn-i}
			\nabla v^{i}_n(x) = \varphi_i(x) \nabla u_n(x) + (1-\varphi_i(x)) \nabla \tilde{u}_{\eta,\nu}(x) + (u_n(x)-\tilde{u}_{\eta,\nu}(x)) \nabla \varphi_i(x).
		\end{equation}
		Using \eqref{eq:mollified_profile_der_bd}, \eqref{eq:slicing-cutoff-bound}, \eqref{eq:slicing-grad-vn-i}, and the uniform boundedness of $W(y,p)$ for bounded $p$, the energy in the transition layer is
		\begin{align}
			&\int_{L_i}\left[\frac{1}{\e_n} W\!\left( \frac{x}{\delta_n}, v^{i}_n(x) \right) + \e_n|\nabla v^{i}_n(x)|^2\right] dx \nonumber\\
			&\leq \int_{L_i} \left[\frac{C}{\e_n}
			+ C\e_n\!\left(|\nabla u_n|^2 + |\nabla \tilde{u}_{\eta,\nu}|^2
			+\frac{|u_n-\tilde{u}_{\eta,\nu}|^2}{\beta^2}\right)\right] dx \nonumber\\
			&\leq \frac{C}{\e_n} \leb{L_i}
			+ C\e_n \int_{L_i} |\nabla u_n|^2 dx
			+ C\e_n \frac{\leb{L_i \cap \{|x\cdot \nu|\leq \eta\}}}{\eta^2}
			+ C\e_n\frac{\|u_n-\tilde{u}_{\eta,\nu}\|^2_{L^2(L_i)}}{\beta^2}.
			\label{eq:slicing-transition-estimate}
		\end{align}
		On the set where $\varphi_i(x) = 0$, we have that $v_n^i(x) = \tilde{u}_{\eta,\nu}(x)$. Again applying \eqref{eq:mollified_profile_der_bd} and uniform boundedness, we derive
		\begin{align}
			&\int_{Q_\nu \cap \{\varphi_i = 0\}}
			\left[\frac{1}{\e_n} W\!\left( \frac{x}{\delta_n}, v^{i}_n(x) \right) + \e_n|\nabla v^{i}_n(x)|^2\right] dx \nonumber\\
			&\leq \int_{(Q_{\nu,\alpha}^s \cup (Q_\nu \setminus Q_\nu^s))
				\cap \{|x\cdot \nu| \leq \eta \}}
			\left[\frac{1}{\e_n} W\!\left( \frac{x}{\delta_n}, \tilde{u}_{\eta,\nu}(x) \right)
			+ \e_n|\nabla \tilde{u}_{\eta,\nu}(x)|^2\right] dx\nonumber\\
			&\leq \leb{(Q_{\nu,\alpha}^s \cup (Q_\nu \setminus Q_\nu^s))
				\cap \{|x\cdot \nu| \leq \eta\}}
			\left(\frac{C}{\e_n} + \frac{C\e_n}{\eta^2}\right).
			\label{eq:slicing-zero-set-estimate}
		\end{align}
        
		  On the set where $\varphi_i(x) = 1$, we have that $v_n^i(x) = u_n(x)$. Thus, combining with \eqref{eq:slicing-transition-estimate} and \eqref{eq:slicing-zero-set-estimate}
		\begin{align*}
			&\int_{Q_\nu} \left[\frac{1}{\e_n} W\!\left( \frac{x}{\delta_n}, v^{i}_n(x) \right)
			+ \e_n|\nabla v^{i}_n(x)|^2\right] dx \nonumber\\
			&\leq \int_{Q^s_\nu} \left[\frac{1}{\e_n} W\!\left( \frac{x}{\delta_n}, u_n(x) \right)
			+ \e_n|\nabla u_n(x)|^2\right] dx \nonumber \\
			&+ \frac{C}{\e_n} \leb{L_i}
			+ C\e_n \int_{L_i} |\nabla u_n|^2 dx
			+ C\e_n \frac{\leb{L_i \cap \{|x\cdot \nu|\leq \eta\}}}{\eta^2}
			+ C\e_n\frac{\|u_n-\tilde{u}_{\eta,\nu}\|^2_{L^2(L_i)}}{\beta^2} \nonumber \\
			& + \leb{(Q_{\nu,\alpha}^s \cup (Q_\nu \setminus Q_\nu^s))
				\cap \{|x\cdot \nu| \leq \eta \}}
			\left(\frac{C}{\e_n} + \frac{C\e_n}{\eta^2}\right).
		\end{align*}
		Averaging over all layers $i=1,\ldots,M$, we apply De Giorgi's slicing argument to find an index $i_n$ such that for $v_n := v_n^{i_n}$, we have
		\begin{align}
			&\int_{Q_\nu} \left[\frac{1}{\e_n} W\!\left( \frac{x}{\delta_n}, v_n(x) \right)
			+ \e_n|\nabla v_n(x)|^2\right] dx \nonumber\\
			&\leq \int_{Q^s_\nu} \left[\frac{1}{\e_n} W\!\left(\frac{x}{\delta_n}, u_n(x) \right)
			+ \e_n|\nabla u_n(x)|^2\right] dx \nonumber\\
			&+ \frac{C\e_n}{M}\left(\frac{\leb{Q^s_{\nu,\alpha}}}{\e_n^2}
			+ \int_{Q^s_\nu} |\nabla u_n|^2 dx
			+ \frac{\leb{Q^s_{\nu,\alpha} \cap \{|x\cdot \nu| \leq \eta\}}}{\eta^2}
			+ \frac{\|u_n-\tilde{u}_{\eta,\nu}\|^2_{L^2(Q_{\nu,\alpha}^s)}}{\beta^2} \right)\nonumber\\
			&+ C\leb{(Q_{\nu,\alpha}^s \cup (Q_\nu \setminus Q_\nu^s))
				\cap \{|x\cdot \nu| \leq \eta\}}
			\left(\frac{1}{\e_n} + \frac{\e_n}{\eta^2}\right)\nonumber\\
			&:=I_n + II_n + III_n.   
			\label{eq:slicing-averaged-estimate}
		\end{align}
		Note that $I_n$ is exactly the quantity we want as the upper bound, and so we need to estimate the other two terms.
		We first analyze $III_n$. By \eqref{eq:slicing-averaged-estimate} and the estimates in
		\eqref{eq:boundary_layer_measure_alpha}--\eqref{eq:boundary_layer_measure_s}, we have
		\begin{align}
			III_n &\leq C \eta (\alpha+(1-s^{N-1})) \left(\frac{1}{\e_n} + \frac{\e_n}{\eta^2}\right) \nonumber\\
			&\leq C(\alpha+(1-s^{N-1}))\left(\frac{\eta}{\e_n} + \frac{\e_n}{\eta}\right).
			\label{eq:slicing-III-bound}
		\end{align}
		Thus, choosing $\eta = \e_n$, we always have $\limsup_{n \to \infty} III_n\leq C(1-s^{N-1})$ as long as $\alpha \to 0$.\\
		Now, we analyze $II_n$. By \eqref{eq:slicing-averaged-estimate},\eqref{eq:boundary_layer_measure_cutoff}, \eqref{eq:boundary_layer_measure_alpha}, we have
		\begin{align}
			II_n &\leq \frac{C\alpha}{M \e_n} + \frac{C\e_n}{M} \int_{Q_\nu^s}  |\nabla u_n|^2 dx + C\frac{\e_n\alpha}{M \eta} + C\frac{\e_n \|u_n-\tilde{u}_{\eta,\nu}\|^2_{L^2(Q_{\nu,\alpha}^s)}}{M \beta^2} \nonumber \\
			&\leq \frac{C\beta}{\e_n} + \frac{C}{M} + C \beta + C\frac{\e_n\|u_n-\tilde{u}_{\e_n,\nu}\|^2_{L^2(Q_\nu)}}{\alpha \beta}.
			\label{eq:slicing-II-bound}
		\end{align} 
		where in the last step we used \eqref{eq:slicing-alpha-M-beta}, our choice of $\eta = \e_n$, the fact that $\e_n \int_{Q_\nu^s} |\nabla u_n|^2 dx$ is uniformly bounded by the energy bound, and that $Q_{\nu,\alpha}^s \subset Q_\nu$. In order to ensure that $II_n \to 0$, we now have to choose $\beta=\beta_n$ and $\alpha=\alpha_n$ with
		\begin{equation}\label{eq:slicing-parameter-conditions}
			\beta_n\ll \e_n,
			\qquad
			\beta_n\ll \alpha_n,
			\qquad
			0<\alpha_n\to 0,
		\end{equation}
		and such that
		\begin{equation*}
			\frac{\e_n}{\alpha_n\beta_n}\|u_n-\tilde u_{\e_n,\nu}\|_{L^2(Q_{\nu})}^2\to 0.
		\end{equation*}
		
		There are many parameter choices that satisfy the above conditions. An easy choice can be made by choosing $\beta_n = \e_n\alpha_n$, which automatically satisfies the first two conditions
		\begin{equation*}
			\beta_n\ll \e_n,
			\qquad
			\beta_n\ll \alpha_n.
		\end{equation*}
		
		Hence, it suffices to choose a strictly positive sequence $\alpha_n \to 0$ such that
		\begin{equation}\label{eq:slicing-alpha-choice-condition}
			\frac{\|u_n-\tilde u_{\e_n,\nu}\|^2_{L^2(Q_{\nu})}}{\alpha_n^2} \to 0.
		\end{equation}
		Since $u_n \to u_\nu$ and $\tilde{u}_{\e_n,\nu}\to u_\nu$ strongly in $L^1(Q_\nu)$, and $\{u_n\}, \{\tilde{u}_{\e_n,\nu}\}$ are uniformly bounded in $L^\infty(Q_\nu)$, we have that $u_n - \tilde{u}_{\e_n,\nu}\to 0$ strongly in $L^2(Q_\nu)$. We can choose 
		\[\alpha_n := \left(\|u_n-\tilde u_{\e_n,\nu}\|_{L^2(Q_{\nu})}+\e_n\right)^\frac{1}{2}, \]
		and by \eqref{eq:slicing-II-bound},\eqref{eq:slicing-parameter-conditions}, and \eqref{eq:slicing-alpha-choice-condition}, have $II_n \to 0$, while
		\eqref{eq:slicing-III-bound} yields $\limsup_{n\to\infty} III_n \leq C(1-s^{N-1})$.
	    Subtracting the upper bound on $\limsup_{n\to\infty} III_n$ from \eqref{eq:slicing-averaged-estimate}, we conclude the inequality in (ii)
        \begin{align*}
    &\limsup_{n\to\infty}\int_{Q_\nu} \left[\frac{1}{\e_n} W\!\left( \frac{x}{\delta_n}, v_n(x) \right)+ \e_n|\nabla v_n(x)|^2\right] dx - C(1-s^{N-1})\\
    &\leq\limsup_{n\to\infty} \int_{Q_\nu^s}\left[\frac{1}{\e_n} W\!\left(\frac{x}{\delta_n}, u_n(x) \right) + \e_n|\nabla u_n(x)|^2\right]\,dx \\
    &\qquad+ \limsup_{n\to\infty} II_n + \limsup_{n\to\infty} III_n - C(1-s^{N-1})\\
    &\leq\limsup_{n\to\infty} \int_{Q_\nu^s}\left[\frac{1}{\e_n} W\!\left(\frac{x}{\delta_n}, u_n(x) \right) + \e_n|\nabla u_n(x)|^2\right]\,dx. 
		\end{align*}
    Finally, since by construction $\eta = \e_n$, we have that $v_n = \tilde{u}_{\e_n,\nu}$ on $Q_\nu \setminus Q_\nu^s$, which concludes the proof.
	\end{proof}

	%%%%%%%%%%%%%%%%%%%%%%%%%%%%%%%%%%%%%%%%%%%%%%%%%
	%%%%%%%%%%%%%%%%%%%%%%%%%%%%%%%%%%%%%%%%%%%%%%%%%
	%%%%%%%%%%%%%%%%%%%%%%%%%%%%%%%%%%%%%%%%%%%%%%%%%
	%%%%%%%%%%%%%%%%%%%%%%%%%%%%%%%%%%%%%%%%%%%%%%%%%

	\section{Compactness}\label{sec: compactness}
	
	In this section we prove pre-compactness of sequences with uniformly bounded energy.
	
	\begin{proof}[Proof of Theorem \ref{thm:main_compactness}]
		Define the function $V:\R\to[0,\infty)$ as
		\[
		\widetilde{V}(p) \coloneqq \inf_{y \in Q} W(y,p).
		\]
		Note that by \ref{W2} and \eqref{eq:lower_bound_W}, it holds that $\{\widetilde{V} =0\}=\{a,b\}$.
		Moreover, using \ref{W3}, we get that
		\[
		\widetilde{V}(p) \geq \frac{1}{R}|p|
		\]
		for all $|p|>R$.
		
		Thus, if $\{u_n\}_n\subset L^1(\o)$ is such that
		\[
		\sup_{n\in\N}\mathcal{E}_n(u_n)<\infty,
		\]
		then
		\[
		\sup_n\int_\o \left[\, \frac{1}{\e_n} \widetilde{V}\left(u_n(x) \right)  \,+ \e_n|\nabla u_n(x)|^2 \,\right] dx<+\infty.
		\]
		Since $\widetilde{V}$ satisfies all the properties of the homogeneous Modica-Mortola, we conclude by applying the classical compactness result for this functional (see \cite{FonsecaTartar}, \cite{Stern}, \cite{Leo}).
	\end{proof}

	%%%%%%%%%%%%%%%%%%%%%%%%%%%%%%%%%%%%%%%%%%%%
	%%%%%%%%%%%%%%%%%%%%%%%%%%%%%%%%%%%%%%%%%%%%
	%%%%%%%%%%%%%%%%%%%%%%%%%%%%%%%%%%%%%%%%%%%%
	%%%%%%%%%%%%%%%%%%%%%%%%%%%%%%%%%%%%%%%%%%%%

	\section{Liminf Inequality}\label{sec:liminf}
	
	The purpose of this section is to establish the lower bound.
	
	\begin{theorem}\label{thm:liminf}
		Assume \ref{W1}-\ref{W5} hold. Let $\{u_n\}_n \subset W^{1,2}(\Omega)$ be such that $u_n \to u\in BV(\o;\{a,b\})$ strongly in $L^1(\Omega)$.
		Then,
		\[
		\liminfn \mathcal{E}_n(u_n)\geq  \mathcal{E}_\infty(u).
		\]
	\end{theorem}

	\begin{proof}
		~\\
		\emph{Step 0.} First, we note that the sequence $\{u_n\}$ can always be assumed to be uniformly bounded in $L^\infty$ and that $W$ is exactly of linear growth. The proof is due to a truncation argument that has been detailed in \cite{CFG_fixed_sup}. 
		
		\emph{Step 1.}  Without loss of generality, let $\{u_n\}_n$ be a sequence such that
		$$\limn \mathcal{E}_n(u_n) =\liminfn \mathcal{E}_n(u_n)<+\infty.$$
		Then, by the compactness result, we can find a subsequence (not relabeled) and $u \in BV(\o;\{a,b\})$ such that $u_n \to u$ in $L^1(\o)$. 
		
		We will prove the inequality through the blow-up technique \cite{FonsecaMuller}. Define the nonegative finite Radon measures $$\mu_n:= \left(\frac{W\left(\frac{x}{\delta_n},u_n\right)}{\e_n}+\e_n |\nabla u_n|^2 \right)\mathcal{L}^N\restr \Omega.$$
		
		By the assumption of a finite limiting energy, we can again take a subsequence (not relabeled) such that $\mu_n \wkstr \mu$ to some non-negative finite Radon measure $\mu$. It suffices to prove that for $\hno$ a.e. $x_0\in\partial^*\{u=a\}\cap \Omega$
		$$\frac{\dd\mu}{\dhno \restr \partial^*\{u=a\} }(x_0)\geq \sigma(\nu(x_0)).$$ 
		
		Fix such a point $x_0$ and set $\nu\coloneqq\nu(x_0)$. Let $Q_\nu(x_0,r_m)$ be a cube centered at $x_0$ with side length $r_m$ such that two of its faces are orthogonal to the normal vector $\nu$. We also suppose that $\{r_m\}_m$ is a decreasing sequence with $r_m \to 0$ and $\mu(\partial Q_\nu(x_0,r_m)) = 0$. We have
		\begin{align}
			\frac{\dd\mu}{\dhno \restr \partial^*\{u=a\} }(x_0)&= \lim_{m\to\infty}\frac{\mu(Q_\nu(x_0,r_m))}{r_m^{N-1}} = \lim_{m\to\infty}\limn\frac{\mu_n(Q_\nu(x_0,r_m))}{r_m^{N-1}}, \nonumber \\
			&= \lim_{m\to\infty}\limn \frac{1}{r_m^{N-1}}\int_{Q_\nu(x_0,r_m)}{\left[\frac{1}{\e_n}W\left(\frac{x}{\delta_n},u_n\right)+\e_n |\nabla u_n|^2\right]\;dx}.
		\end{align}
		First, we rescale to the unit cube $Q_\nu$ by the change of variables $x = x_0 + r_m z$ to get
		\begin{align*}
			&\frac{1}{r_m^{N-1}}\int_{Q_\nu(x_0,r_m)}{\left[\frac{1}{\e_n}W\left(\frac{x}{\delta_n},u_n\right)+\e_n |\nabla u_n|^2\right]\;dx}.\\
			&= \lim_{m\to\infty} \lim_{n\to\infty} r_m\int_{Q_\nu}{\left[\frac{1}{\e_n} W\left(\frac{x_0+r_m z}{\delta_n},u_n(x_0+r_m z)\right)+\e_n|\nabla u_n(x_0+r_m z)|^2\right]\;dz}.
		\end{align*}
		
		We now decompose $\frac{x_0}{\delta_n} := \ceil{\frac{x_0}{\delta_n}} - s_n $ and use the 
		periodicity of $W$ to simplify the term,
		\begin{align*}
			&\lim_{m\to\infty} \lim_{n\to\infty} r_m\int_{Q_\nu}{\left[\frac{1}{\e_n} W\left(\frac{x_0+r_m z}{\delta_n},u_n(x_0+r_m z)\right)+\e_n|\nabla u_n(x_0+r_m z)|^2\right]\;dz}\\
			&= \lim_{m\to\infty} \lim_{n\to\infty} \int_{Q_\nu}{\left[\frac{r_m}{\e_n} W\left(\frac{r_m z}{\delta_n}-s_n,u_{n,m}(z)\right)+\frac{\e_n}{r_m}|\nabla u_{n,m}(z)|^2\right]\;dz},
		\end{align*}
		where we have used the notation: $u_{n,m}(z) := u_n(x_0+r_mz)$.\\
		As shown in \cite{CriFonHagPop}, we have
		$$\lim_{m\to\infty} \lim_{n\to\infty} \|u_{n,m}(y)-u_{\nu}\|_{L^1(Q_\nu)} \to 0.$$
		
		Apply the change of variables $z := y_{n,m} := y + \frac{\delta_n}{r_m}s_n$ to rewrite this integral as
		\[\lim_{m\to\infty} \lim_{n\to\infty} \int_{Q_\nu-\frac{\delta_n}{r_m}s_n}{\left[\frac{r_m}{\e_n} W\left(\frac{r_m y}{\delta_n},u_{n,m}(y_{n,m})\right)+\frac{\e_n}{r_m}|\nabla u_{n,m}(y_{n,m})|^2\right]\;dy}.\]
		
		Fix a length $s \in (0,1)$. Since $\frac{\delta_n}{r_m}s_n \to 0$ as $n \to \infty$, $Q_\nu (0,s)=: Q_\nu^s \subset Q_\nu-\frac{\delta_n}{r_m}s_n$ for all $n$ large enough. Thus, we can get a lower bound by restricting the integral to the smaller cube $Q_\nu^s$. 
		\begin{align*}
			&\lim_{m\to\infty} \lim_{n\to\infty} \int_{Q_\nu-\frac{\delta_n}{r_m}s_n}{\left[\frac{r_m}{\e_n} W\left(\frac{r_m y}{\delta_n},u_{n,m}(y_{n,m})\right)+\frac{\e_n}{r_m}|\nabla u_{n,m}(y_{n,m})|^2\right]\;dy}\\
            &\quad\geq \lim_{m\to\infty} \lim_{n\to\infty} \int_{Q_\nu^s}{\left[\frac{r_m}{\e_n} W\left(\frac{r_m y}{\delta_n},u_{n,m}(y_{n,m})\right)+\frac{\e_n}{r_m}|\nabla u_{n,m}(y_{n,m})|^2\right]\;dy}
		\end{align*}
		
		Now apply a diagonal argument to find a subsequence $\{n_m\}_m$, such that
		$$\eta_m := \frac{\e_{n_m}}{r_m},\qquad L_m : = \frac{r_m}{\delta_{n_m}},\qquad y_m:= \frac{s_{{n_m}}}{L_m},\qquad \tilde{u}_m(y):= u_{n_m,m}(y+y_m),$$
		satisfy $$\eta_m \to 0, \qquad L_m \to \infty, \qquad \eta_m L_m \to 0,\qquad y_m \to 0, \qquad \tilde{u}_m \to u_{0,\nu},$$
		and such that 
		\begin{align*}
			&\lim_{m\to\infty} \lim_{n\to\infty} \int_{Q_\nu^s}{\left[\frac{r_m}{\e_n} W\left(\frac{r_m y}{\delta_n},u_{n,m}(y_{n,m})\right)+\frac{\e_n}{r_m}|\nabla u_{n,m}(y_{n,m})|^2\right]\;dy}\\
			&= \lim_{m\to\infty} \int_{Q_\nu^s}{\left[\frac{1}{\eta_m} W\left(L_m y,\tilde{u}_{m}(y)\right)+ {\eta_m}|\nabla \tilde{u}_{m}(y)|^2\right]\;dy}.
		\end{align*}
		
		We apply Proposition \ref{prop:slicing} to the sequence $\{\tilde{u}_m\}_m$ to obtain a new sequence $\{v_m\}_m$ such that $v_m = \tilde{u}_{\eta_m,\nu}$ on $\partial Q_\nu$, $v_m \to u_\nu$ in $L^1(Q_\nu)$, and
		\begin{align*}
			&\lim_{m\to\infty} \int_{Q_\nu^s}{\left[\frac{1}{\eta_m} W\left(L_m y,\tilde{u}_{m}(y)\right)+ {\eta_m}|\nabla \tilde{u}_{m}(y)|^2\right]\;dy}\\
        &\geq\limsup_{n\to\infty}\int_{Q_\nu}\left[\frac{1}{\eta_m} W\!\left(L_m y, v_m(y) \right) + \eta_m|\nabla v_m(x)|^2\right] \,dy
				- C(1-s^{N-1})\\
			&\geq \limsup_{m\to\infty} \int_{Q_\nu}{2\sqrt{W\left(L_m y,v_m(y)\right)}|\nabla v_m(y)|\;dy} - O(1-s),
		\end{align*}
		where we have applied Young's inequality in the last line.\\
        
		Up until now, we have neither used the multiplicative nature of the potential $W$ nor the scalar nature of the fields. Here, we bring in those assumptions to finish the lower bound. Firstly, using \ref{W5}, we write
		\begin{align*}
			&\limsup_{m\to\infty} \int_{Q_\nu}{2\sqrt{W\left(L_m y,v_m(y)\right)}|\nabla v_m(y)|\;dy} - O(1-s)\\
			&= \limsup_{m\to\infty} \sum_i\int_{Q_\nu \cap L_m^{-1}G_i}{2\sqrt{f_i(L_m y)\widetilde{W}\left(v_m(y)\right)}|\nabla v_m(y)|\;dy} - O(1-s)\\
			&\geq \limsup_{m\to\infty} \sum_i \int_{Q_\nu\cap L_m^{-1}G_i}{\sqrt{f_i(L_m y)}|\nabla (\Phi \circ v_m)|\;dy} - O(1-s),
		\end{align*}
		where $\Phi$ is the scalar geodesic distance function for $\widetilde{W}$ defined as 
        $$\Phi(z) = \int_a^z 2\sqrt{\widetilde{W}(s)} ds.$$.
		
		The scalar nature of the fields allows us to apply the coarea formula to get
		\begin{align*}
			& \limsup_{m\to\infty} \sum_i \int_{Q_\nu\cap L_m^{-1}G_i}{\sqrt{f_i(L_m y)}|\nabla (\Phi \circ v_m)|\;dy} - O(1-s)\\
			&= \limsup_{m\to\infty} \int_{0}^{\Phi(b)}\sum_i\int_{\partial^*\{\Phi \circ v_m > t\}\cap (Q_\nu \cap L_m^{-1}G_i)}{\sqrt{f_i(L_m y)}\;\dhno dt} - O(1-s).
		\end{align*}
		First, we note that for almost every $t$, the boundary $\partial^*\{\Phi \circ v_m > t\}$ has null \\ $\hno$-measure intersection with the boundaries of the sets $G_i$. Indeed, define the set of partition boundaries $S_m : = \cup_{i<j} Q_\nu \cap (\partial^*(L_m^{-1}G_i) \cap \partial^*(L_m^{-1}G_j))$. As this is a finite set of boundaries, the Lebesgue measure of $S_m$ is $0$. On the other hand, applying the coarea formula to the Lipschitz function $\Phi \circ v_m$ we obtain
		\begin{align*}
			\int_{0}^{\Phi(b)} \mathcal{H}^{N-1}(\partial^*\{\Phi \circ v_m > t\} \cap S_m) dt &= \int_{S_m} |\nabla (\Phi \circ v_m)| d\mathcal{L}^N = 0. 
		\end{align*}
		
		This ensures that for almost every $t$, the set $\partial^*\{\Phi \circ v_m > t\}$ has null $\mathcal{H}^{N-1}$-measure intersection with $S_m$. 
		Now we average over $t$ to find a level set $F_m:= \{\Phi \circ v_m > t_m\}$ such that $\mathcal{H}^{N-1}(\partial^*F_m \cap S_m) =  0$ and
		\begin{align*}
			&\limsup_{m\to\infty} \int_{0}^{\Phi(b)}\sum_i\int_{\partial^*\{\Phi \circ v_m > t\}\cap (Q_\nu \cap L_m^{-1}G_i)}{\sqrt{f_i(L_m y)}\;\dhno dt} - O(1-s)\\
			&\geq\limsup_{m\to\infty} \Phi(b)\sum_i \int_{\partial^*F_m\cap (Q_\nu \cap L_m^{-1}G_i)}{\sqrt{f_i(L_m y)}\;\dhno} - O(1-s)\\
			&= \limsup_{m\to\infty} \frac{\Phi(b)}{L_m^{N-1}}\sum_i \int_{\partial^*L_mF_m\cap L_m Q_\nu \cap G_i}{\sqrt{f_i(y)}\;\dhno} - O(1-s).
		\end{align*}
		
		Finally, to bring this into the more desirable form of the $d_W$ distance, we note that since the points where the $\partial^*F_m$ intersect the boundaries of the sets $G_i$ have null $\mathcal{H}^{N-1}$-measure, we can use that inside $G_i$, $d_W(y) = \sqrt{f_i(y)}\Phi(b)$, to rewrite the above as
        \begin{equation}
        \label{eq: energy_LmFm}
            \limsup_{m\to\infty} \frac{1}{L_m^{N-1}}\int_{\partial^*L_mF_m\cap L_m Q_\nu}{\dd_W(y)\;\dhno} - O(1-s). 
        \end{equation}

		It remains to modify $L_m F_m$ near the boundary of $L_m Q_\nu$ so that it is admissible for the cell-problem while having asymptotically smaller energy. We fix some $s' \in (s,1)$ which will be chosen appropriately at the end of the proof. 
		Recall the notation $\nu^\perp_-$ for the halfspace with normal $\nu$. Consider the set $\widetilde{F}_m := (L_mF_m \cap L_m Q_\nu^{s'}) \cup (\nu^\perp_- \cap L_m (Q_\nu \setminus Q_\nu^{s'}))$. 
		Now we estimate the energy of $\widetilde{F}_m$. Note that this set only differs from $L_m F_m$ in the region $L_m Q_\nu \setminus L_m Q_\nu^{s'}$, and we also have to pay extra energy on the interface $\partial L_m Q_\nu^{s'}$ where we glue the two sets together. Thus, we can estimate:
		\begin{align*}
			\frac{1}{L_m^{N-1}}\int_{\partial^*\widetilde{F}_m\cap L_m Q_\nu}{\dd_W(y)\;\dhno} &\leq \frac{1}{L_m^{N-1}}\int_{\partial^*L_m F_m \cap L_m Q_\nu^{s'}}{\dd_W(y)\;\dhno}\\ 
			&+ \frac{1}{L_m^{N-1}}\int_{\partial^*\nu^\perp_-\cap (L_m Q_\nu \setminus L_m Q_\nu^{s'})}{\dd_W(y)\;\dhno}\\
			&+ \frac{1}{L_m^{N-1}}\int_{\partial L_m Q_\nu^{s'} \cap (L_m F_m \triangle \nu^\perp_-)}{\dd_W(y)\;\dhno}\\
			&=: I_m + II_m + III_m.
		\end{align*}
		Note that $I_m$ is upper bounded by the energy we already have computed \eqref{eq: energy_LmFm}, and thus we need to show that $II_m, III_m$ are bounded by terms which can be made arbitrarily small.
        
        We start with $II_m$. By the uniform upper bound on $\dd_W$ and the fact that $\partial^*\nu^\perp_-$ is a plane, we obtain
		\begin{align*}
			&\frac{1}{L_m^{N-1}}\int_{\partial^*\nu^\perp_-\cap (L_m Q_\nu \setminus L_m Q_\nu^{s'})}{\dd_W(y)\;\dhno} \\
			&\qquad \leq C(1-s'^{N-1}) \leq O(1-s).
		\end{align*}
		Now we estimate $III_m$. Again using the uniform upper bound on $\dd_W$, we have
		\begin{align*}
			&\frac{1}{L_m^{N-1}}\int_{\partial L_m Q_\nu^{s'} \cap (L_m F_m \triangle \nu^\perp_-)}{\dd_W(y)\;\dhno}\\
			&\leq C \frac{1}{L_m^{N-1}} \hno(\partial L_m Q_\nu^{s'}\cap (L_m F_m \triangle \nu^\perp_-)) \\
			&= C \hno(\partial Q_\nu^{s'}\cap (F_m \triangle\frac{1}{L_m}\nu^\perp_-))\\
			&= C \hno(\partial Q_\nu^{s'}\cap (F_m \triangle \nu^\perp_-)),
		\end{align*}
		where in the last step we used the fact that $\nu^\perp_-$ is scale invariant to assert $\frac{1}{L_m}\nu^\perp_- = \nu^\perp_- $. 
		Note that as $m \to \infty$, $F_m$ converges to $\nu^\perp_- \cap Q_\nu$, i.e. $\chi_{F_m}\to\chi_{\nu^\perp_- \cap Q_\nu}$ by the strong convergence of $v_m$ to $u_{0,\nu}$ and (iii) from Proposition \ref{prop:slicing}. Thus, by averaging over $s' \in (s,1)$, we can find $s'_m$ such that
		\begin{align*}
			&\limsup_{m\to\infty} \hno(\partial Q_\nu^{s'_m}\cap (F_m \triangle \nu^\perp_- ))\\
			&\leq \limsup_{m\to\infty} \frac{1}{1-s}\int_{s}^{1}{\hno(\partial Q_\nu^{s'}\cap (F_m \triangle \nu^\perp_-)) ds'}\\
			&= \limsup_{m\to\infty}\frac{1}{1-s}\leb{(Q_\nu \setminus Q_\nu^s)\cap(F_m \triangle \nu^\perp_-)}\;dx = 0.
		\end{align*}
		
		This shows that for appropriate choices of $s'_m$, we can ensure that $III_m$ vanishes as $m$ goes to infinity. $II_m$ adds an error of $O(1-s)$, and we can put all the terms together to infer that the energy of $\widetilde{F}_m$ is asymptotically no larger than the energy of $L_m F_m$. Noting that $\widetilde{F}_m$ is a competitor for the cell problem defining $\sigma(\nu)$ in \Cref{prop:cell_plane-like}, we get the lower bound
		\begin{align*}
			&\limsup_{m\to\infty} \frac{1}{L_m^{N-1}}\int_{\partial^*L_mF_m\cap L_m Q_\nu}{\dd_W(y)\;\dhno} \\
			&\geq \limsup_{m\to\infty} \frac{1}{L_m^{N-1}}\int_{\partial^*\widetilde{F}_m \cap L_m Q_\nu}{\dd_W(y)\;\dhno} - O(1-s)\\
			& \geq \sigma_{\dd_W}(\nu) - O(1-s).
		\end{align*}
		Since $s$ can be chosen arbitrarily close to $1$, we obtain the required lower bound.
	\end{proof}

	%%%%%%%%%%%%%%%%%%%%%%%%%%%%%%%%%%%%%%%%%%%%
	%%%%%%%%%%%%%%%%%%%%%%%%%%%%%%%%%%%%%%%%%%%%
	%%%%%%%%%%%%%%%%%%%%%%%%%%%%%%%%%%%%%%%%%%%%
	%%%%%%%%%%%%%%%%%%%%%%%%%%%%%%%%%%%%%%%%%%%%

	\section{Limsup inequality}\label{sec:limsup}
	
	This section is devoted to the construction of a recovery sequence for the mass-constrained functional.
	Namely, we prove the following.
	
	\begin{theorem}\label{thm:limsup}
		Let $\{\e_n\}_{n}, \{\delta_n\}_{n}\subset(0,\infty)$ be infinitesimal sequences such that
		\begin{equation}\label{eq:regime_limsup}
		\lim_{n\to\infty}\frac{\e_n}{\delta_n}= 0.
		\end{equation}
		Assume \ref{W1}-\ref{W5} to hold.
		Let $m\in(0,|\Omega|)$, and let $u\in BV(\Omega;\{a,b\})$ be such that
		\[
		\int_\Omega u(x) \dd x =  ma+(|\o|-m)b.
		\]
		Then, there exists $\{u_n\}_n\subset W^{1,2}(\Omega)$ such that $u_n\to u$ strongly in $L^1(\Omega)$ and
		\[
		\lim_{n\to\infty} \mathcal{E}_n(u_n) = \mathcal{E}_\infty(u).
		\]
	\end{theorem}
	
	To prove this result, we first need to establish the existence of a recovery sequence for space-dependent potentials without assuming the mass constraint.
	
	\begin{proposition}\label{prop:recovery_dW}
		Assume that \ref{W1}-\ref{W5} hold.
		Let $\{\lambda_n\}_n\subset(0,1)$ be an infinitesimal sequence.
		Let $\nu\in\S^{N-1}$, and let $E_\nu\subset\R^N$ be the plane-like minimizer in the direction $\nu$ for $\dd_W$.
        Set
        \[
        u\coloneqq a\ca_{E_\nu} + b\ca_{\R^N\setminus E_\nu}.
        \]
		Then, there exists $\{u_n\}_n\subset W^{1,2}_{\mathrm{loc}}(\R^N)$ with $u_n\to u$ strongly in $L^1_{\mathrm{loc}}(\R^N)$ such that
		\[
		\lim_{n\to\infty} \int_{D} \left[\frac{1}{\lambda_n} W(x,u_n(x))
		+ \lambda_n|\nabla u_n(x)|^2 \right]\dd x
		= \int_{\partial^* E_\nu\cap D} \dd_W(x) \dhno(x),
		\]
		for all open bounded sets $D\subset\R^N$ with Lipschitz boundary such that
		\[
		\hno(\partial^*E_\nu \cap \partial D) = 0.
		\]
		Moreover, if $\nu\in\widetilde{\Q}^{N-1}$, there exist linearly independent vectors $v_1,\dots,v_{N-1}\in \nu^\perp$, and $T>0$ such that
		\[
		u_n(x+kT v_i) = u_n(x),
		\]
		for all $x\in \R^N$, all $k\in\N$, all $i\in\{1,\dots,N-1\}$, and all $n\in\N$.
	\end{proposition}
	
	\begin{proof}
		\emph{Step 1: Recovery sequence.}
		Let $\{r_k\}_k$ be an increasing sequence of positive numbers with $r_k\to\infty$ as $k\to\infty$ such that, setting $Q_k\coloneqq r_k(-1/2,1/2)^N$, it holds
		\[
		\hno(\partial^*E_\nu\cap \partial Q_k)=0,
		\]
		for all $k\in\N$.
		For each $k\in\N$, the result of \cite{CriDeuPig} ensures that there exists $(v^k_n)_n\subset W^{1,2}(Q_k)$ with $v^k_n\to u$ in $L^1(Q_k)$ as $n\to\infty$ such that
		\begin{equation}\label{eq:prop_conv_vnk}
		\left[\frac{1}{\lambda_n} W(x,v^k_n(x))
			+ \lambda_n|\nabla v^k_n(x)|^2 \right] \mathcal{L}^N\restr Q_k
				\wkstr \dd_W(x) \dhno\restr\partial^* E_\nu\cap Q_k,
		\end{equation}
		as $n\to\infty$, where the last convergence is meant in the weakly$^*$ sense of measures.
		Moreover, note that
		\begin{equation}\label{eq:v_k1}
		v^{k+1}_n(x) = v^k_n(x)
		\end{equation}
		for all $k\in\N$, $n\in\N$, and $x\in Q_{k-1}$.
		Define, for each $n\in\N$, the function $u_n\in W^{1,2}_{\mathrm{loc}}(\R^N)$ as
		\[
		u_n(x)\coloneqq v^k_n(x),
		\]
		for $x\in\R^N$, where $k\in\N$ is such that $x\in Q_{k-1}$.
		Note that by \eqref{eq:v_k1}, the function $u_n$ is well defined.
		Moreover, it holds that $u_n\to u$ strongly in $L^1_{\mathrm{loc}}(\R^N)$.
		Finally, the convergence of the energy follows by \eqref{eq:prop_conv_vnk}.\\

		\emph{Step 2: Periodic property.} Since $\nu\in\widetilde{\Q}^{N-1}$, there exist linearly independent vectors $v_1,\dots,v_{N-1}\in \nu^\perp_-$, and $T>0$ such that
		\[
		\ca_{E_\nu}(x+kT v_i) = \ca_{E_\nu}(x),
		\]
		for all $x\in \R^N$, all $k\in\N$, and all $i\in\{1,\dots,N-1\}$.
		Thus, a careful inspection of the construction of the recovery sequence (it is indeed a \emph{local} construction) provided in \cite[Theorem 7.1]{CriDeuPig} yields the desired property.
	\end{proof}

	We now prove the main result of this section.
	
	\begin{proof}[Proof of Theorem \ref{thm:limsup}]
		Without loss of generality, Theorem \ref{thm:main_compactness} ensures that we can assume that $F\coloneqq \{u=a\}$ has finite perimeter in $\Omega$.
        Let $\mathcal{A}_{\mathrm{reg}}$ be the family of sets
		$A\subset\Omega$ with $|A|=m$ and with $\partial A\cap\Omega$ contained in a finite union of hyperplanes whose normals are in $\widetilde{\Q}^{N-1}$.\\
		
		\textbf{Step 1: Reduction to sets with polyhedral interface.}
		We claim that it suffices to prove the result in the case in which $u\in BV(\Omega;\{a,b\})$ is such that $F\coloneqq \{u=a\}\in\mathcal{A}_{\mathrm{reg}}$.
		Indeed, assume that for each $G\in\mathcal{A}_{\mathrm{reg}}$ there exists $\{u_n\}_n\subset H^1(\Omega)$ with
		\[
		u_n\to u\coloneqq a\ca_G + b\ca_{\Omega\setminus G} \quad\text{in } L^1(\Omega),\quad\quad\quad
		\mathcal{E}_n(u_n)\to \mathcal{E}_\infty(u).
		\]
        Let $u\in BV(\Omega;\{a,b\})$ and set $F\coloneqq \{u=a\}$.
		We now show that there exists a sequence of sets $\{F_k\}_k\subset\mathcal{A}_{\mathrm{reg}}$ with
		\[
		\ca_{F_k}\to \ca_{F}\quad \text{in } L^1(\Omega),\quad\quad\quad
		\mathcal{E}_\infty(u_k) \to \mathcal{E}_\infty(u),
		\]
		where, for each $k\in\N$, we define $u_k\coloneqq a\ca_{F_k} + b\ca_{\Omega\setminus F_k}$.
        Then, a standard diagonal argument yields the desired claim.

        We are then left to show the existence of the sequence $\{F_k\}_k$.
		Using classical approximations of sets of finite perimeter with sets with polyhedral boundary (see, for instance, \cite[Lemma A.7]{baldo}), there exists a sequence of sets $\{F_k\}_k\subset\R^N$ with polyhedral boundary such that $\ca_{F_k}\to \ca_{F} \quad \text{ in } L^1$, and with $|F_k|=|F|$ for all $k\in\N$.
		We can further require the normal to each hyperplane where $\partial F_k$ lies has normal in $\widetilde{\Q}^{N-1}$ (see \cite[Lemma 5.25]{CFG_moving_sub}).
		The convergence of the energy follows from Reshetnyak's Continuity Theorem (see, for instance, \cite[Theorem 2,39]{AFP}), since the function $\nu\mapsto \sigma(\nu)$ is continuous (see Proposition \ref{prop:prop_wide_sigma} (ii)).\\

		\textbf{Step 2: Local recovery sequence on hyperplanes.}
        Fix $\nu\in \widetilde{\Q}^{N-1}$, and $\bar{y}\in\R^N$ and let $\Sigma\subset \bar{y}+\nu^\perp$ be an $(N-1)$-dimensional open polyhedral set.
        Define
		\[
		\Sigma_\eta \coloneqq \{\bar{y}+t\nu\in\R^N : \bar{y}\in\Sigma,\,t\in(-\eta,\eta) \}.
		\]
        We claim that there exists $\{u_n\}_n\subset W^{1,2}(\Sigma_\eta)$ such that
        \[
        \lim_{n\to\infty} \| u_n - v_{\nu,\bar{y}}  \|_{L^1(\Sigma_\eta)} =0,\quad\quad
        \lim_{n\to\infty} \mathcal{E}_n(u_n;\Sigma_\eta) = \sigma_{\dd_W}(\nu)\hno(\Sigma),
        \]    
        where
        \[
        v_{\nu,\bar{y}} \coloneqq 
        \left\{
        \begin{array}{ll}
        a & \text{ if }  x\cdot \nu > \bar{y}, \\
        b & \text{ if }  x\cdot \nu < \bar{y}.
        \end{array}
        \right.
        \]
		Fix $\lambda>0$.\\        
        
        \textbf{Step 2.1: Construction of the recovery sequence.}
        Let $Q_{\nu}\subset\R^N$ be a unit cube centered at the origin with two faces orthogonal to $\nu$, and the others orthogonal to elements $w_1,\dots,w_{N-1}\in \widetilde{\Q}^{N-1}$.
        This is possible thanks to a standard Gram-Schmidt procedure.
		Let $M>0$ be the constant provided by Theorem \ref{thm:Caffa_lsc}.
		Let $T>2M$ be such that
		\begin{equation}\label{eq:estimate_sigma_nu}
			\frac{1}{T^{N-1}} \int_{TQ_{\nu}\cap \partial^* E_{\nu}} \dd_W(y)\,\dhno(y)
			\leq \sigma_{\dd_W}(\nu) + \lambda,
		\end{equation}
		where $E_{\nu}\subset\R^N$ is the plane-like minimizer in the direction $\nu$ for $\dd_W$.
		Using Theorem \ref{thm:Caffa_lsc}, up to taking a larger $T>2M$, we can assume that there exist linearly independent vectors $v_1,\dots,v_{N-1}\in \nu^\perp$, and $T>0$ such that
		\begin{equation}\label{eq:ass}
		\ca_{E_\nu}(x+kT v_i) = \ca_{E_\nu}(x),\quad\quad\quad
		W(x+kT v_i, p) = W(x,p),
	    \end{equation}
		for all $x\in \R^N$, all $k\in\N$, all $p\in\R$, and all $i\in\{1,\dots,N-1\}$.
		Choosing coordinates suitably, we may take of $Q_\nu$ are orthogonal to $v_1,\dots,v_{N-1}, \nu$.
		Moreover, observe that, since $T>2M$, we have that $\partial E_{\nu}$ does not intersect the two faces of $\partial (TQ_{\nu})$ orthogonal to $\nu$.
		Finally, without loss of generality, we can further assume that
		\begin{equation}\label{eq:transversal_E_nu}
		\hno(\partial^*E_\nu \cap \partial(TQ_\nu)) = 0,
		\end{equation}
        since this condition holds for a.e. $T>0$.
        Note that
        \[
        \lambda_n\coloneqq \frac{\varepsilon_n}{\delta_n}\to0.
        \]
        Let $\{v_n\}_n\subset W^{1,2}_{\mathrm{loc}}(\R^N)$ be the sequence given by Proposition \ref{prop:recovery_dW} relative to the sequence $\{\lambda_n\}_n$.
        For each $n\in\N$, let $z_n\in\Z^N$ be such that
        \[
        |\delta_n z_n - \bar{y}|\leq \sqrt{N}\delta_n,
        \]        
        and define the function $u_n\in W^{1,2}(\Sigma_\eta)$ as
        \[
        u_n(x)\coloneqq v_n\left( \frac{x}{\delta_n} - z_n \right).
        \]
        We claim that $u_n\to v_{\nu,\bar{y}}$ in $L^1(\Sigma_\eta)$. Indeed, using (ii) of Theorem \ref{thm:Caffa_lsc}, we get that
        \[
        \{x\in \R^N : v_n \neq a\ca_{E_\nu} + b\ca_{\R^N\setminus E_\nu}\}\subset \{ x\in\R^N : |x\cdot \nu|\leq 2M\},
        \]
        for $n$ large enough, and thus
        \[
        \lim_{n\to\infty} \| u_n - v_{\nu,\bar{y}} \|_{L^1(\Sigma_\eta)}= 0,
        \]
        since $z_n\to0$.\\

        \textbf{Step 2.2: Energy estimate.}
        We now show that
        \[
		\limsup_{n\to\infty}\mathcal{E}_n(u_n;\Sigma_\eta)
		\leq (\sigma(\nu) + \lambda) \hno(\Sigma).
		\]
		Let
		\[
		\mathcal{L}\coloneqq \left\{ \sum_{i=1}^{N-1} Tn_iw_i \,:\, n_i\in\Z \right\},
		\]
		and let $\{z_i\}_{i\in\N}$ be an enumeration of it.
        Set
        \[
        \Sigma\times \R\nu \coloneqq \{ x\in\R^N : x=y+t\nu, y\in\Sigma, t\in\R \}.
        \]
		For each $n\in\N$, define
		\[
		I_n\coloneqq \{ i\in\N \,:\, \delta_n(z_i + \overline{TQ_\nu}) \subset \Sigma\times \R\nu \},
		\]
		\[
		B_n\coloneqq \{ i\in\N\setminus I_n \,:\, \delta_n(z_i + TQ_\nu) \cap (\Sigma\times \R\nu) \neq\emptyset \}.
		\]
		Recall that $\Sigma$ is open, and therefore the set of indexes $I_n$ identifies the rescaled cubes that are compactly contained in $\Sigma\times\R\nu$, while the set of indexes $B_n$ identifies those whose interior intersects $\partial\Sigma\times\R\nu$.
		Note that
		\begin{equation}\label{eq:aympt_indexes}
			\lim_{n\to\infty} \#I_n \delta_n^{N-1}T^{N-1} = \hno(\Sigma),\quad\quad\quad
			\lim_{n\to\infty} \#B_n \delta_n^{N-1}T^{N-1} = 0,
		\end{equation}
		where $\#I_n$ and $\#B_n$ denote the number of elements of $I_n$ and of $B_n$, respectively.
		Observe that second limit in \eqref{eq:aympt_indexes} follows from the fact that $\mathcal{H}^{N-2}(\partial\Sigma)<\infty$.\\

		Using the periodicity of $E_\nu$ and of $\dd_W$, for each $n\in\N$, we can write
		\begin{align*}
        \mathcal{E}_n(u_n;\Sigma_\eta)&=
			\# I_n \delta_n^{N-1} \int_{TQ_\nu} \left[\frac{\delta_n}{\varepsilon_n} W(x,v_n(x))
			+ \frac{\varepsilon_n}{\delta_n} |\nabla v_n(x)|^2\right] \, \dd x
			+ R_n \\
            &\leq \# I_n \delta_n^{N-1} T^{N-1}(\sigma_{\dd_W}(\nu) + \lambda) + R_n,
		\end{align*}
		where
		\begin{equation}\label{eq:R_n}
			R_n\leq C\delta_n^{N-1} \# B_nT^{N-1},
		\end{equation}
		for some $C>0$ independent of $n$, and in the last step we used \eqref{eq:estimate_sigma_nu}.
        Thus, by \eqref{eq:aympt_indexes} and \eqref{eq:R_n}, we obtain that
        \[
        \limsup_{n\to\infty}\mathcal{E}_n(u_n;\Sigma_\eta)
            \leq (\sigma_{\dd_W}(\nu) + \lambda)\hno(\Sigma),
        \]
        as desired.\\

		\textbf{Step 3: Recovery sequence for sets in $\mathcal{A}_{\mathrm{reg}}$.}
		Let $F\in \mathcal{A}_{\mathrm{reg}}$.
		Let $\nu_1,\dots\nu_k\in \widetilde{\Q}^N$, and $y_i\in\R$ be such that
		\begin{equation}\label{eq:polyhedral_boundary}
			\partial F\cap\Omega \subset \bigcup_{i=1}^k \Sigma^i,
		\end{equation}
        where
        \[
        \Sigma^i \coloneqq \{ x\in \R^N : x\cdot \nu_i = y_i \}.
        \]
        Set
        \[
        S\coloneqq (\partial F\setminus \partial^* F)\cup (\partial F\cap \partial \Omega).
        \]
        For $\theta>0$ and $n\in\N$, define
        \[
		S_n \coloneqq \bigcup_{x\in S} B\left(x, 3M \theta\delta_ n \right),
		\]
        and
        \[
		\Sigma^i_n \coloneqq \{z+t\nu_i\in\R^N : z\in\Sigma^i,\,t\in(-3M\delta_n, 3M\delta_n) \}.
		\]
        Since the set $F$ is polyhedral, it is possible to find $\theta>0$ and $\bar{n}\in\N$
        such that
        \[
        \Sigma^i_n \cap \Sigma^j_n\setminus S_n = \emptyset,
        \]
        for all $i,j\in\{1,\dots,k\}$ with $i\neq j$ and all $n\geq \bar{n}$.
        Without loss of generality, we can assume that each set $\Sigma^i\setminus S_n$ is polyhedral, for all $n\geq \bar{n}$.
        Using Step 3, for each $i\in\{1,\dots, k\}$ and $n\geq\bar{n}$, there exists $u^i_n\in H^1(\Sigma^i_n)$ with
        \begin{equation}\label{eq:uin}
        \|u^i_n - v_{\nu_i, y_i}\|_{L^1(\Sigma^i_n)} \leq \frac{1}{n},\quad\quad
        u^i_n = v_{\nu_i, y_i} \text{ on } \partial \Sigma^i_n,
        \end{equation}
        and
        \begin{equation}\label{eq:uin_energy}
        \limsup_{n\to\infty}\mathcal{E}_n(u^i_n;\Sigma^i_n)
            \leq \sigma_{\dd_W}(\nu_i)\hno(\Sigma^i\setminus S_n) + \frac{1}{n}.
        \end{equation}
        Therefore, we define
        \[
        u_n(x)\coloneqq 
        \left\{
        \begin{array}{ll}
        u^i_n(x) & \text{ in } \Sigma^i_n,\\
        & \\
        w_n(x) & \text{ in } S_n,\\
        & \\
        u(x) & \text{ else}.
        \end{array}
        \right.
        \]
        where $w_n\in H^1(S_n)$ is a suitable extension such that $u_n\in H^1(\Omega)$, $a\leq w_n\leq b$, and $\|\nabla w_n\|_{L^\infty} \leq C\varepsilon_n^{-1}$
        Using this, together with \eqref{eq:uin} and \eqref{eq:uin_energy}, we obtain that $\{u_n\}_n$ is the desired recovery sequence for the functional without the mass constraint.\\

    	\textbf{Step 4: Fixing the mass constraint.} 
        Set
        \[
         M\coloneqq \int_\Omega u\,\mathrm{d}x,\qquad M_n\coloneqq\int_\Omega u_n\,\mathrm{d}x,\qquad \Delta_n\coloneqq M-M_n.
        \]
        If $\Delta_n=0$, there is nothing to do.
        We describe the case $\Delta_n>0$; if $\Delta_n<0$, use the ball in the $b$-phase and interchange $a$ and $b$.
        
        First of all, we observe that $\Delta_n\to0$, since $u_n\to u$ in $L^1(\Omega)$.
        Let $x_a\in F$, $x_b\in \Omega\setminus F$, and $\rho>0$ be such that
        \begin{equation}\label{eq:reservoirs}
         \overline{B(x_a,\rho)}\subset F\cap\Omega,\qquad
         \overline{B(x_b,\rho)}\subset\Omega\setminus\overline F.
        \end{equation}
        In particular, for sufficiently large $n$, $u_n=a$ in $\overline{B(x_a,\rho)}$ and $u_n=b$ in $\overline{B(x_b,\rho)}$.
        For $r>0$ write $h_n(r)\coloneqq \min\{r,\varepsilon_n\}$ and define the radial cutoff
        \[
         \phi_{n,r}(x)=
         \begin{cases}
          1&|x-x_a|\leq r,\\[2pt]
          \dfrac{r+h_n(r)-|x-x_a|}{h_n(r)}
              &r<|x-x_a|<r+h_n(r),\\[5pt]
          0&|x-x_a|\geq r+h_n(r).
         \end{cases}
        \]
        The map
        \[
        r\mapsto\int\phi_{n,r}\,\dd x
        \]
        is continuous, strictly increasing, tends to zero as $r\to 0$, and is bounded below by $\omega_Nr^N$. Thus, for all sufficiently large $n$, it is possible to choose $r_n>0$ with $r_n+h_n(r_n)<\rho$ and
        \begin{equation}\label{eq:masschoice}
         (b-a)\int_{\mathbb{R}^N}\phi_{n,r_n}(x)\,\mathrm{d}x=\Delta_n.
        \end{equation}
        In particular,
        \begin{equation}\label{eq:radius}
         r_n^N\leq\frac{\Delta_n}{(b-a)\omega_N},
        \end{equation}
        and the right-hand side vanishes as $n\to\infty$.
        Define
        \[
         v_n\coloneqq u_n+(b-a)\phi_{n,r_n}.
        \]
        Then, it holds that $v_n\in H^1(\Omega)$, $a\leq v_n\leq b$, and, from \eqref{eq:masschoice}, that
        \begin{equation}\label{eq:exactmass}
         \int_\Omega v_n\,\mathrm{d}x=M,\qquad
         \|v_n-u_n\|_{L^1(\Omega)}=\Delta_n\longrightarrow0.
        \end{equation}
        Moreover, since $v_n$ is uniformly bounded in $n$, we get that
        \begin{equation}\label{eq:dropenergy}
         0\leq \mathcal{E}_n(v_n) - \mathcal{E}_n(u_n)
         \leq C(r_n+h_n)^{N-1}
               \left(\frac{h_n(r_n)}{\varepsilon_n}+\frac{\varepsilon_n}{h_n(r_n)}\right).
        \end{equation}
        We claim that the right-hand side of \eqref{eq:dropenergy} vanishes as $n\to\infty$.
        Indeed, if $r_n\geq\varepsilon_n$, we have that
        \begin{equation}\label{eq:dropenergy_1}
        C(r_n+h_n)^{N-1}
               \left(\frac{h_n(r_n)}{\varepsilon_n}+\frac{\varepsilon_n}{h_n(r_n)}\right) \leq Cr_n^{N-1}.
        \end{equation}
        On the other hand, if $r_n<\varepsilon_n$, we can estimate
        \begin{equation}\label{eq:dropenergy_2}
         C(r_n+h_n)^{N-1}
               \left(\frac{h_n(r_n)}{\varepsilon_n}+\frac{\varepsilon_n}{h_n(r_n)}\right) \leq C\left(\frac{r_n^N}{\varepsilon_n}+\varepsilon_nr_n^{N-2}\right)
         \leq C\varepsilon_n^{N-1},
        \end{equation}
        Consequently, since $N\geq2$, from \eqref{eq:dropenergy}, \eqref{eq:dropenergy_1}, and \eqref{eq:dropenergy_2}, we get that
        \[
         \lim_{n\to\infty} |\mathcal{E}_n(v_n) - \mathcal{E}_n(u_n)|= 0.
        \]
        This concludes the proof.
	\end{proof}

	%%%%%%%%%%%%%%%%%%%%%%%%%%%%%%%%%%%%%%%%%%%%
	%%%%%%%%%%%%%%%%%%%%%%%%%%%%%%%%%%%%%%%%%%%%
	%%%%%%%%%%%%%%%%%%%%%%%%%%%%%%%%%%%%%%%%%%%%
	%%%%%%%%%%%%%%%%%%%%%%%%%%%%%%%%%%%%%%%%%%%%

	\section{The limiting energy is truly anisotropic}\label{sec:example}

	In this section we provide an explicit example illustrating that the limiting energy density $\sigma$ might be truly anisotropic.
	
	\begin{figure}
		\centering
		\includegraphics[width=0.5\linewidth]{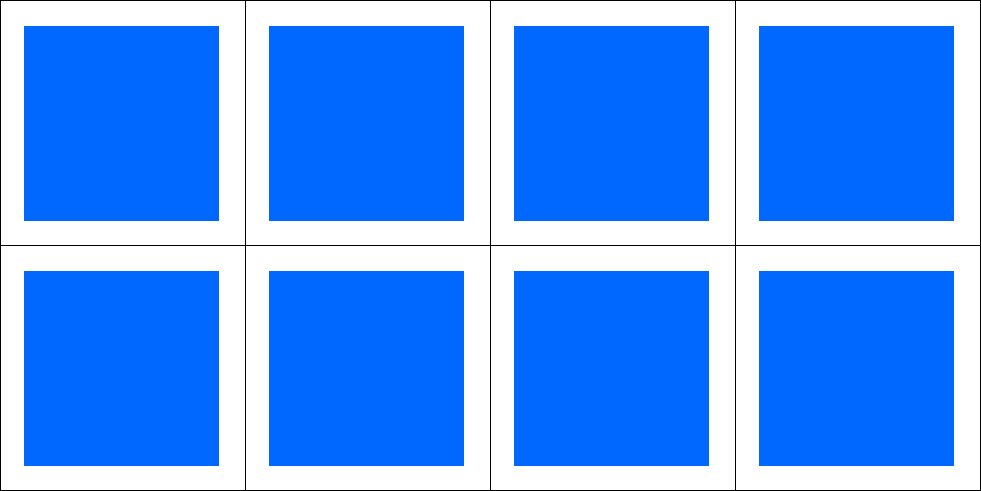}
		\caption{A depiction of the potential $W$: in the blue region it is $2$ times as large as in the other part of $\R^2$. Therefore, a plane-like minimizer should try to avoid this blue region. For $\nu_1=e_1$ it is possible to do it.
			Nevertheless, for $\nu_2=(1,1)$ it is not possible.
			The plane-like minimizer for $\nu_2$ will have a higher energy.}
		\label{fig:example}
	\end{figure}
	
	Let $N=2$, and set
	\[
	E_1\coloneqq \left(-\frac{2}{5}, \frac{2}{5} \right)^2,
	\quad\quad\quad
	E_2\coloneqq Q\setminus E_1.
	\]
	Define a $(-1/2,1/2)^2$-periodic function $W:\R^2\times\R\to\R$ as
	\[
	W(x,p)\coloneqq
	\left\{
	\begin{array}{ll}
		2(p^2-1)^2 & \text{ if } x\in E_1,\\
		(p^2-1)^2 & \text{ if } x\in E_2.
	\end{array}
	\right.
	\]
	Note that
	\begin{equation}\label{eq:W_E12}
		W(x,p) > W(y,p),
	\end{equation}
	for all $x\in E_1$, $y\in E_2$, and $p\in\R\setminus\{\pm1\}$.
	
	Let $\nu_1\coloneqq e_1$, and $\nu_2\coloneqq (1,1)$.
	We claim that
	\[
	\sigma(\nu_1)\neq \sigma(\nu_2).
	\]
	Namely, the energy density $\sigma$ is not constant, making the limiting energy $\mathcal{E}_\infty$ truly anisotropic.
	
	Indeed, using \eqref{eq:W_E12}, it is easy to see that a plane-like minimizer for $\nu_1$ is given by
	\[
	E_{\nu_1}\coloneqq \left\{ x\in\R^2 : x\cdot \nu_1<\frac{9}{20}\right\},
	\]
	since $2/5< 9/20 < 1/2$.
	This gives that
	\begin{align*}
	\sigma(\nu_1) &= \lim_{T\to\infty} \frac{1}{T} \int_{\partial E\cap T Q_\nu} \dd_W(x)\, \dd\mathcal{H}^1(x) \\ 
	&= \dd_W(x) \\
	&= 2\int_{-1}^1 (1-p^2) dp.
	\end{align*}
	
	Now, consider $\nu_2$. By Theorem \ref{thm:Caffa_lsc}, we get that $E_{\nu_2}$ is $S$-periodic in the direction $\nu_2^\perp$, for some $S>0$.
	Then, we get
	\[
	\sigma(\nu_2) = \frac{1}{S}\left[ 2\mathcal{H}^1(\partial^*E_{\nu_2}\cap E_1) + \mathcal{H}^1(\partial^*E_{\nu_2}\cap \overline{E_2})  \right] \int_{-1}^1 2(1-p^2) dp .
	\]
	We claim that
	\begin{equation}\label{eq:cliam_example}
	2\mathcal{H}^1(\partial^*E_{\nu_2}\cap E_1) + \mathcal{H}^1(\partial^*E_{\nu_2}\cap \overline{E_2}) > S,
	\end{equation}
	which will give the desired conclusion.
	
	To prove the claim, we consider two cases.
	Assume that
	\[
	\mathcal{H}^1(\partial^*E_{\nu_2}\cap E_1) = 0.
	\]
	Observe that, by minimality, $\partial^* E_{\nu_2}$ is a finite union of segments.
	Nevertheless, there are no straight lines parallel to $\nu_2$ that do not intersect $E_1$. Thus, we assert the claim.
	
	On the other hand, if
	\[
	\mathcal{H}^1(\partial^*E_{\nu_2}\cap E_1) >0,
	\]
	using the fact that
	\[
	\mathcal{H}^1(\partial^*E_{\nu_2}\cap \overline{E_2}) + \mathcal{H}^1(\partial^*E_{\nu_2}\cap E_1) \geq S,
	\]
	we obtain \eqref{eq:cliam_example}.

	\begin{remark}
		Note that we also expect the limiting surface energy to be anisotropic in the regime $\varepsilon\sim\delta$. However, in that case, it is more difficult to provide an \emph{explicit} example to that effect.
		This is because the cell formula for the limiting energy density involves a minimization problem. In contrast, in the case studied in this paper, we are averaging the energy of a hyperplane over increasingly large cubes.
	\end{remark}

	%%%%%%%%%%%%%%%%%%%%%%%%%%%%%%%%%%%%%%%%%%%%
	%%%%%%%%%%%%%%%%%%%%%%%%%%%%%%%%%%%%%%%%%%%%
	%%%%%%%%%%%%%%%%%%%%%%%%%%%%%%%%%%%%%%%%%%%%
	%%%%%%%%%%%%%%%%%%%%%%%%%%%%%%%%%%%%%%%%%%%%

	\subsection*{Acknowledgment}
	RC was partially supported under NWO-OCENW.M.21.336, MATHEMAMI - Mathematical Analysis of phase Transitions in HEterogeneous MAterials with Materials Inclusions (https://doi.org/10.61686/EYVFT65519).
	The research of IF was partially supported by the National Science Foundation (NSF) under grant DMS-2108784 and DMS-2342349. L.G was partially supported by the Deutsche Forschungsgemeinschaft–320021702/GRK2326– Energy, Entropy, and Dissipative Dynamics (EDDy). L.G. also acknowledges support from the RTG grant of the Department of Mathematics, at the University of Utah (Award no. NSF DMS-2136198).

	%%%%%%%%%%%%%%%%%%%%%%%%%%%%%%%%%%%%%%%%%%%%
	%%%%%%%%%%%%%%%%%%%%%%%%%%%%%%%%%%%%%%%%%%%%
	%%%%%%%%%%%%%%%%%%%%%%%%%%%%%%%%%%%%%%%%%%%%
	%%%%%%%%%%%%%%%%%%%%%%%%%%%%%%%%%%%%%%%%%%%%

	\bibliographystyle{siam}
	\bibliography{Bibliography}

\end{document}